\documentclass[12pt,letterpaper,titlepage]{amsart}

\usepackage[utf8]{inputenc}
\usepackage{amsmath,amssymb,amsthm,amsfonts,amscd,mathtools}
\IfFileExists{amsaddr.sty}{\usepackage{amsaddr}}{}
\IfFileExists{lmodern.sty}{\usepackage{lmodern}}{}
\usepackage{xcolor,enumitem}
\usepackage[
  paper=a4paper,
  portrait=true,
  textwidth=425pt,
  textheight=650pt,
  tmargin=3cm,
  marginratio=1:1
]{geometry}
\usepackage[hidelinks]{hyperref}

\numberwithin{equation}{section}
\newcommand{\C}{\mathbb{C}}
\newcommand{\R}{\mathbb{R}}
\newcommand{\Z}{\mathbb{Z}}

\newcommand{\N}{\mathbb{N}}
\newcommand{\eps}{\varepsilon}
\newcommand{\dd}{\,\mathrm{d}}
\newcommand{\cA}{\mathcal{A}}

\newcommand{\cR}{\mathcal{R}}
\newcommand{\cO}{\mathcal{O}}
\newcommand{\cP}{\mathcal{P}}
\newcommand{\cU}{\mathcal{U}}
\newcommand{\hgt}{\operatorname{ht}}
\newcommand{\vol}{\operatorname{vol}}

\newcommand{\g}{\mathfrak g}
\newcommand{\af}{\mathfrak a}
\newcommand{\nf}{\mathfrak n}

\newcommand{\SL}{\operatorname{SL}}
\newcommand{\SO}{\operatorname{SO}}

\newcommand{\id}{\mathbf 1}
\newcommand{\supp}{\operatorname{supp}}
\newcommand{\indlim}{\varinjlim}
\newcommand{\bs}{\backslash}
\newcommand{\de}{\mathrm{dexp}}

\newtheorem{theorem}{Theorem}[section]
\newtheorem{proposition}[theorem]{Proposition}
\newtheorem{lemma}[theorem]{Lemma}
\newtheorem{corollary}[theorem]{Corollary}
\theoremstyle{definition}
\newtheorem{remark}[theorem]{Remark}
\newtheorem{definition}[theorem]{Definition}

\title{A sharp analytic Dixmier--Malliavin theorem}
\author[Gimperlein]{Heiko Gimperlein}
\email{heiko.gimperlein@uibk.ac.at}
\address{Universit\"at Innsbruck, Engineering Mathematics\\
Technikerstr. 13, 6020 Innsbruck}

\author[Kr\"otz]{Bernhard Kr\"otz}
\email{bkroetz@gmx.de}
\address{Universit\"at Paderborn, Institut f\"ur Mathematik\\Warburger Stra\ss e 100,
33098 Paderborn}

\date{}

\begin{document}

\begin{abstract}
We prove an analytic factorization theorem of Dixmier--Malliavin type for stepwise representations $(\pi,E)$ of connected real Lie groups $G$ on regular inductive limits of complete locally convex spaces. The representations may have double-exponential growth. Our main result shows that there exists a natural algebra $\cA^{\mathrm{dexp}}(G)$ of analytic functions on $G$ with double-exponential decay such that $E^\omega=\Pi(\cA^{\mathrm{dexp}}(G))\,E^\omega$. This decay is essentially optimal for such an analytic factorization. As an application we treat weakly automorphic forms beyond moderate growth, including polynomials in the modular invariant $j$.
\end{abstract}

\maketitle
\tableofcontents

\section{Introduction}

Let $\mathcal A$ be an algebra and $\mathcal M$ be
an $\mathcal A$-module. We say that $\mathcal M$ has the \emph{factorization
property} if
\[
 \mathcal M=\mathcal A\cdot\mathcal M
 :=\operatorname{span}\{a\cdot m\mid a\in\mathcal A,\ m\in\mathcal M\},
\]
and the \emph{strong factorization property} if every element of $\mathcal M$
is a single product $a\cdot m$.

Such factorization properties have been considered in different contexts. Cohen \cite{c59} proved that a Banach algebra $\mathcal A$ with a bounded approximate identity, like $\mathcal A = L^1(G)$, satisfies $\mathcal A = \mathcal A \cdot \mathcal A$. The extension to Banach modules was shown by Hewitt \cite{H64}. In this article we are interested in the spaces of smooth or analytic vectors, $E^\infty$ and $E^\omega$, associated to representations $(\pi,E)$ of a real Lie group $G$. If $E$ is a  Fr\'echet space, the convolution algebra of test functions $C_c^\infty(G)$ acts on $E$ as
\begin{equation}\label{eq:intro_Pi}
 \Pi(f)v=\int_G f(g)\,\pi(g)v\dd g \qquad (v \in E, \ f \in C_c^\infty(G)).
\end{equation}
By a classical observation of G{\aa}rding \cite{Garding},  vectors of the form $\Pi(f)v$ are smooth and span a dense subspace of $E$. Dixmier and Malliavin \cite{dixmal} proved that this subspace equals $E^\infty$: $$E^\infty = \Pi(C_c^\infty(G)) E^\infty = \Pi(C_c^\infty(G)) E.$$ In particular, $E^\infty$ has the factorization property as a module over $C_c^\infty(G)$.

Corresponding factorizations of the space of analytic vectors require an algebra of analytic functions, instead of $C_c^\infty(G)$, with sufficiently rapid decay at infinity. Similar to G{\aa}rding's result, Nelson \cite{Nelson} proved the density of analytic vectors for Banach representations using the heat kernel. A factorization theorem for $E^\omega$ was shown in \cite{GKL}: 
\[
 E^\omega = \Pi(\cA(G))\,E^\omega = \Pi(\cA(G))\,E.
\]
The algebra $\cA(G)$ here is a natural convolution algebra of superexponentially decaying analytic functions on $G$. The limited decay at infinity restricts this result to representations $(\pi,E)$ which are of moderate (exponential) growth in terms of the geodesic distance $r(g)$ from $g\in G$ to the unit element $e$, such as Banach or $F$-representations. Related strong factorization theorems for ultradifferentiable and analytic vectors of representations of $(\R^d,+)$ and specific kinds of Lie groups have recently been obtained in \cite{CDAVZ,DHV,DPV}, with the same growth restrictions, and in \cite{GT}. 

In this article we establish an analytic factorization theorem under essentially optimal conditions on the allowed growth. Natural examples with faster than exponential growth arise in the context of weakly automorphic forms. The modular invariant $j$, viewed as a function on $\SL(2,\Z)\bs\SL(2,\R)$, grows exponentially in the height of the cusp, and spaces of functions with such growth carry regular representations which can grow doubly exponentially at infinity. Section \ref{sec:automorphic} discusses their factorization.\\

To describe the permitted class, we let $G$ be a connected real Lie group and $E=\indlim E_n$ be a regular inductive limit of complete locally convex spaces $E_1\subset E_2\subset\cdots$. A linear action $\pi$ of $G$ on $E$ is called a \emph{stepwise representation} if
$\pi(G)E_n\subset E_{n+1}$ and the map $G\times E_n\to E_{n+1}$ is continuous for every $n$. It is \emph{of at most double-exponential growth} if for every $n$ there are constants $C_n,b_n>0$ such that for each continuous
seminorm $p$ on $E_{n+1}$ there is a continuous seminorm $q$ on $E_n$ with
\[
 p(\pi(g)v)\leq C_n\exp\bigl(e^{b_nr(g)}\bigr)\,q(v),
 \qquad g\in G,\ v\in E_n ;
\]
see Definitions~\ref{def step bounded} and~\ref{def super bounded}. Thus $G$ need not preserve the spaces $E_n$, and the growth rates $b_n$ may increase
with $n$. Every Banach or $F$-representation is of this type, with $E_n=E$ for all $n$. 

By the same formula as \eqref{eq:intro_Pi}, the action $(\pi,E)$ induces an action of an algebra $\cA^\de(G) \subset \cA(G)$ of analytic functions of double-exponential decay. Our main result shows the factorization property for $E^\omega$: 
\begin{theorem}\label{thm:intro}
Let $G$ be a connected real Lie group, and let $(\pi,E)$ be a stepwise representation of $G$ of at most double-exponential growth. Then
\[
 E^\omega=\Pi(\cA^\de(G))\,E^\omega=\Pi(\cA^\de(G))\,E .
\]
\end{theorem}
This theorem is a consequence of Theorem \ref{thm:group-factorization} and Corollary \ref{cor:factorization-identity}. 
In Remark \ref{sec:optimality} we note that the considered double-exponential decay is essentially optimal for analytic factorizations. The Phragm\'{e}n-Lindel\"{o}f principle shows that a non-zero function which is holomorphic on a strip cannot decay faster. \\

Motivating examples for stepwise representations include the regular representation on inductive limits of weighted function spaces on homogeneous spaces $X=G/H$. There the growth is exponential in a power of a natural height function on $X$, see Section~\ref{sec:homogeneous}. 

Of particular interest is the case of a lattice $H=\Gamma$ in a semisimple Lie group $G$, where these spaces contain weakly automorphic forms such as $j$. In Section~\ref{sec:automorphic} we apply Theorem \ref{thm:intro} to this setting. We denote by $K$ a maximal compact subgroup of $G$. A smooth, right $K$-finite eigenfunction of the center of $\cU(\g)$ on $X=\Gamma\bs G$ is called a \emph{weakly automorphic form}. It is an automorphic form if, in addition, it has moderate growth, that is, if it is bounded by a power of the height of $X$. Miatello and Wallach \cite{MW} constructed weakly automorphic forms without moderate growth in real rank one. The most prominent example is the modular invariant $j$ on $\SL(2,\Z)\bs\SL(2,\R)$, which grows like
$e^{2\pi\operatorname{Im}z}$ in the cusp. We
show that $j$ and, more generally, all polynomials $P(j)$ are analytic vectors for the right regular representation on the function spaces of Section~\ref{sec:homogeneous}. Theorem \ref{thm:intro} implies their factorization.\\

To prove Theorem \ref{thm:intro}, we first consider the case $G = (\R,+)$ in Section \ref{sec:line}. The proof is based on a new Bezout identity on the real line,
\[
 m_1(\xi)\cosh(a\xi)+m_2(\xi)=1,
\]
involving the Fourier transforms $m_j=\widehat{\phi_j}$ of functions $\phi_1,\phi_2 \in \cA^\de(\R)$ of double-exponential decay. We consider this as an identity for the symbols of the Fourier multiplication operators $m_j(i\partial_x)$, which are given by convolution with $\phi_j \in \cA^\de(\R)$. For every $v \in E^\omega$ and sufficiently small $a >0$, we may also apply $\cosh(ia \partial_x)$ to the
orbit map $\gamma_v(x) = \pi(x)v$ and conclude that
$$(\cosh(ia \partial_x)\ \gamma_v) \ast \phi_1 + \gamma_v \ast \phi_2 = \gamma_v.$$
The theorem follows by evaluating in $0$. \\
As in \cite{GKL}, the rigid nature of analytic functions requires a global geometric approach in the general case. By refining the functional calculus of Cheeger, Gromov and Taylor \cite{CGT} for the Laplace-Beltrami operator, the
general proof then closely mirrors the argument for $(\R,+)$, using the convolution operators $m_j\left(\sqrt{\Delta} \right)$.\\

\par\noindent {\bf Declaration of AI use}. The authors used GPT (OpenAI) and Claude (Anthropic) at various stages of manuscript preparation to assist with writing, editing, and proofreading. The mathematical ideas and proofs are entirely the authors' own. The authors take full responsibility for the final manuscript.
\bigskip 

\noindent \emph{Notation:} In this article the Fourier transform is normalized as
$\widehat f(\xi)=\int_{\R} f(t)e^{-it\xi}\,\dd t.$

\section{Analytic factorization on the real line}
\label{sec:line}
\subsection{A convolution algebra and the factorization theorem}

For $\delta, \alpha>0$, let $U_\delta=\{z\in\C:|\mathrm{Im}\,z|<\delta\}$ and define
\begin{equation}\label{eq:Adelta-alpha-def}
 \cA^{\mathrm{dexp}}_{\delta,\alpha} =  \left\{
 \phi\in\cO(U_{\delta})\mid 
 \sup_{x+iy\in U_{\delta}}
 e^{N e^{\alpha|x|}}|\phi(x+iy)|<\infty
 \text{ for every }N>0
 \right\}.
\end{equation}
We consider the following space of analytic functions of double-exponential decay, 
\begin{equation}\label{eq:Adexp-def}
 \cA^{\mathrm{dexp}}(\R)=
 \bigcup_{\alpha>0}\ \bigcup_{\delta>0}
 \cA^{\mathrm{dexp}}_{\delta,\alpha}.
\end{equation}
\begin{remark} \label{sec:optimality}Note that 
$\cA^{\mathrm{dexp}}_{\delta,\alpha}\neq\{0\}$ if and only if $0<\alpha<\frac{\pi}{2\delta}$
and, in particular, $\cA^{\mathrm{dexp}}(\R) \neq \{0\}$.
Indeed, if $0<\alpha<\lambda<\frac{\pi}{2\delta}$, the entire function $f_{\lambda}(z)=\exp\bigl(-\cosh(\lambda z)\bigr)$
belongs to $\cA^{\mathrm{dexp}}_{\delta,\alpha}$. Conversely, suppose that $f\in\cO(U_\delta)$ satisfies
\begin{equation}\label{eq:critical-decay}
 |f(x+iy)|
 \leq C\exp\bigl(-c e^{\alpha|x|}\bigr),
 \qquad x+iy\in U_\delta,
\end{equation}
for some $C,c>0$ and $\alpha\geq\frac{\pi}{2\delta}$.
Then $f\equiv0$ by a standard application of the Phragm\'{e}n-Lindel\"of principle, see \cite[Th. 12.9]{Rudin}. 
\end{remark}

Whenever $\phi\in L^1(\R)$ and $w$ is bounded and holomorphic on a
strip, we define their convolution as
\[
 (\phi*w)(z)=\int_{\R}\phi(t)w(z-t)\dd t.
\]

\begin{proposition}\label{prop:algebra}
The space $\cA^{\mathrm{dexp}}(\R)$ is a convolution
algebra.  
More precisely, let $ \phi\in\cA^{\mathrm{dexp}}_{\delta_1,\alpha_1}$ and 
$\psi\in\cA^{\mathrm{dexp}}_{\delta_2,\alpha_2}$. 
Then, with $ \delta=\min(\delta_1,\delta_2)$ and $\gamma=\frac12\min(\alpha_1,\alpha_2)$
one has $\phi*\psi\in\cA^{\mathrm{dexp}}_{\delta,\gamma}$.
\end{proposition}

\begin{proof}
Invariance of $\cA^{\mathrm{dexp}}(\R)$ under addition and scalar multiplication follows after replacing
both strip widths and both rates by their respective minima.

To show the invariance under convolution, we let $N>0$ and $\beta:=\min(\alpha_1,\alpha_2)$,
$\gamma:=\beta/2$.
The defining estimates, used with the constant $2N$, give
$C_N>0$ such that, for $z=x+iy\in U_{\delta}$ and $t\in\R$,
\begin{align*}
 |\phi(z-t)\psi(t)|
 &\leq C_N
 \exp\bigl(-2N e^{\beta|x-t|}-2N e^{\beta|t|}\bigr).
\end{align*}
Since
$ \max\{|x-t|,|t|\}\geq |x|/2$,
we have
\[
 e^{\beta|x-t|}+e^{\beta|t|}
 \geq e^{\gamma|x|}.
\]
Splitting the exponent into two equal parts therefore yields
\begin{align*}
 |(\phi*\psi)(x+iy)|
 \leq
 C_N e^{-N e^{\gamma|x|}}
 \int_{\R}
 e^{-N(e^{\beta|x-t|}+e^{\beta|t|})}\dd t
 \leq
 C_N' e^{-N e^{\gamma|x|}},
\end{align*}
where
$C_N' \leq C_N\int_{\R}e^{-N e^{\beta|t|}}\dd t<\infty$.
The same majorants justify differentiation
under the integral and show that $\phi*\psi$ is holomorphic on
$U_{\delta}$.  As $N>0$ was arbitrary, the assertion follows.
\end{proof}
The main theorem of this section is the following factorization on the real line:
\begin{theorem}\label{thm:main}
Let $0<d<a<\eps$ and $0<\alpha<\pi/(2(a+d))$. There exist even
functions $\phi_1,\phi_2\in\cA^{\mathrm{dexp}}_{d,\alpha}$, real on
$\R$, such that for every bounded, holomorphic function $v$ on $U_\eps$,
\begin{equation}\label{eq:main-factorization}
 v=\phi_1*T_av+\phi_2*v\qquad\text{on }U_{\eps-a},
 \qquad T_av(z):=\tfrac12\bigl(v(z+ia)+v(z-ia)\bigr).
\end{equation}
In particular, 
$T_av$ is bounded and holomorphic on $U_{\eps-a}$.
\end{theorem}

\subsection{Bezout identity and proof of factorization theorem}

Our starting point is the one-term factorization
\[
                    v=r_a*T_av 
\]
or, equivalently, the identity $r_a*T_a=\delta_0$. To see where $r_a$ comes from, recall that $T_a$ averages
translation by $ia$ and by $-ia$. On the Fourier mode $e^{iz\xi}$ these
translations act by $e^{-a\xi}$ and $e^{a\xi}$, so the multiplier of
$T_a$ is $\cosh(a\xi)$. Its reciprocal is the Fourier transform of
the kernel
\begin{equation}\label{eq:r-def}
  r_a(z)=\frac{1}{2a\cosh(\pi z/(2a))},
  \qquad
  \widehat r_a(\xi)=\frac{1}{\cosh(a\xi)}.
\end{equation}
For $v$ bounded and holomorphic on $U_\eps$ and $0<a<\eps$, Taylor expansion gives
\[
  T_av(z)=\frac{v(z+ia)+v(z-ia)}{2}
         =\sum_{k=0}^\infty
           \frac{a^{2k}}{(2k)!}(-\partial_z^2)^k v(z).
\]
This series converges locally uniformly on $U_{\eps-a}$, since on
each compact subset the radius in the Cauchy inequalities can be taken strictly larger
than $a$.

The limitation of the one-term formula is the decay of the kernel. By \eqref{eq:r-def}, $r_a(x)$ decreases only exponentially as $|x|\to\infty$, whereas the algebra $\cA^{\mathrm{dexp}}(\R)$ requires double-exponential decay. We therefore seek a holomorphic factor $H$ that improves the decay of $r_a$ without changing the part that reproduces $v$. That part comes from the simple poles at $ia$ and $-ia$. Indeed, shifting the two  contours in $v=r_a*(T_av)$ to $\R+ia$ and $\R-ia$ moves $T_a$ from $v$ to the kernel $r_a$. The two resulting principal-value integrals cancel, because $r_a(x+ia)=-r_a(x-ia)$, but two contributions remain from small half-circles that avoid the poles at $\pm ia$. Since $\mathrm{Res}_{\pm ia}r_a=\mp i/\pi$, each of them equals $\tfrac{1}{2}v(z)$.  Multiplication by $H$ preserves these residues precisely when $H(ia)=H(-ia)=1$.

A natural choice for the decay is given by the function $\exp(-\cosh(\lambda z))$ from Remark \ref{sec:optimality}. It has the same value at $\pm ia$, so a constant prefactor
gives the required normalization. Choose the parameters so that
\begin{equation}\label{eq:parameter-condition}
             0<d<a,\qquad
             0<\alpha<\lambda<\frac{\pi}{2(a+d)},
\end{equation}
and set
\begin{equation}\label{eq:H-def}
  H(z)=H_{a,\lambda}(z)
      =\exp\bigl(\cos(\lambda a)-\cosh(\lambda z)\bigr).
\end{equation}
Writing the regularized kernel as $r_a+q$, we have
\begin{align}
  \phi_1(z)=\phi_{1,a,\lambda}(z)&=H(z)r_a(z),
       \label{eq:phi1-def}\\
  q(z)=q_{a,\lambda}(z)&=(H(z)-1)r_a(z).
       \label{eq:q-def}
\end{align}
The interpolation makes $q$ holomorphic across both poles, but does
not give it rapid decay. In fact $q(x)/r_a(x)\to-1$ as $|x|\to\infty$.

The one-term identity tells us how to correct for this change.
Replacing $r_a$ by $\phi_1$ adds $q*T_av$. Moving the two imaginary
translations from $v$ to $q$ gives $(T_aq)*v$, so the second kernel
must be $\phi_2=-T_aq$. Although $q$ still has an exponential tail,
its two translates cancel that tail exactly. Indeed, for
$z\in U_d\setminus\{0\}$,
\[
  r_a(z+ia)=-\frac{i}{2a\sinh(\pi z/(2a))}=-r_a(z-ia).
\]
Thus the terms coming from the constant $-1$ in $H-1$ disappear,
leaving
\begin{equation}\label{eq:phi2-def}
  \phi_2(z)=\phi_{2,a,\lambda}(z)
   =-\frac{q(z+ia)+q(z-ia)}{2}
   =\frac{i\bigl(H(z+ia)-H(z-ia)\bigr)}
          {4a\sinh(\pi z/(2a))}.
\end{equation}
The first expression shows that the quotient is regular at zero.

With $m_j=\widehat{\phi_j}$, the construction gives at once the key Bezout identity   
\begin{equation}\label{eq:bezout}
                m_1(\xi)\cosh(a\xi)+m_2(\xi)=1 .
\end{equation}
Indeed, the contribution of $\widehat q(\xi)\cosh(a\xi)$ from the
first term is canceled by the second. We now verify that both kernels
belong to the stated algebra and justify the contour shifts giving
the identity.

\begin{lemma}\label{lem:H-decay}
Assuming \eqref{eq:parameter-condition}, there are $C,c>0$ such that,
for $z=x+iy\in U_{a+d}$,
\begin{align}
  |H(z)|&\le C\exp(-c e^{\lambda|x|}).\label{eq:H-decay}
\end{align}
\end{lemma}

\begin{proof}
For $|u|\le a+d$ we have
\[
  |H(x+iu)|
   =\exp\bigl(\cos(\lambda a)-\cosh(\lambda x)\cos(\lambda u)\bigr).
\]
Here $\cos(\lambda u)\ge\cos(\lambda(a+d))>0$. Since
$\cosh(\lambda x)\ge\tfrac12 e^{\lambda|x|}$, the same estimate
applies at $u=y$ and at $u=y\pm a$.
\end{proof}

\begin{proposition}\label{prop:kernels-in-Adexp}
For every $0<\alpha<\lambda$ the kernels $\phi_1,\phi_2$ belong to
$\cA^{\mathrm{dexp}}_{d,\alpha}$.
\end{proposition}

\begin{proof}
Since $d<a$, the denominator of $\phi_1$ has no zero on the closed
strip $|\operatorname{Im}z|\le d$. The only zero of the denominator
in \eqref{eq:phi2-def} on that strip is the removable one at the
origin. For $|x|\ge1$ both reciprocal denominators are bounded
uniformly in $y$. Lemma~\ref{lem:H-decay} and boundedness on the
remaining compact rectangle therefore give
\begin{equation}\label{eq:phi-basic-decay}
  |\phi_j(x+iy)|\le C\exp(-c e^{\lambda|x|})
        \qquad (|y|\le d,\ j=1,2).
\end{equation}
For every $N>0$ and $\alpha<\lambda$, the function
$N e^{\alpha|x|}-c e^{\lambda|x|}$ is bounded above. This is the
defining estimate of $\cA^{\mathrm{dexp}}_{d,\alpha}$.
\end{proof}

We conclude this section with the proof of the factorization on the real line.

\begin{proof}[Proof of Theorem~\ref{thm:main}]
Let $v$ be bounded and holomorphic on $U_\eps$, and fix $z\in U_{\eps-a}$. To prove the
one-term formula, integrate
\[
                  \frac{v(z-w)}{\sinh(\pi w/(2a))}
\]
around the positively oriented rectangle with vertices $\pm R\pm ia$.
The only pole inside is $w=0$, with residue $(2a/\pi)v(z)$.
The vertical integrals tend to zero because $v$ is bounded and the
denominator grows exponentially there. On the horizontal sides,
$\sinh(\pi(t\pm ia)/(2a))=\pm i\cosh(\pi t/(2a))$.
The residue theorem therefore gives
\[
  v(z)=\int_{\R}
     \frac{v(z-t+ia)+v(z-t-ia)}{4a\cosh(\pi t/(2a))}\,\dd t
      =(r_a*T_av)(z).
\]

For $q$ there is no residue. It is holomorphic on a neighbourhood of
$|\operatorname{Im}w|\le a$ and decreases exponentially there,
uniformly in the imaginary part, by \eqref{eq:q-def} and the estimate
for $H$ in Lemma~\ref{lem:H-decay}. Shifting the two contours to
$\R+ia$ and $\R-ia$, respectively, gives
\[
                    q*T_av=(T_aq)*v=-\phi_2*v .
\]
Adding this equality to the one-term formula yields
$\phi_1*T_av=v-\phi_2*v$ on $U_{\eps-a}$.
Proposition~\ref{prop:kernels-in-Adexp} gives the asserted kernel
membership. Finally, taking $v(z)=e^{iz\xi}$ for $\xi\in\R$ and
evaluating at $z=0$ proves \eqref{eq:bezout} pointwise.
\end{proof}

\section{Geometric analysis and kernel estimates on Lie groups}
\label{sec:lie-group-extension}

We now explain how the preceding key Bezout identity \eqref{eq:bezout} can be transported to an
arbitrary connected real Lie group.  This is a refinement of the
argument in \cite{GKL}, based on the functional calculus of Cheeger,
Gromov, and Taylor \cite{CGT} and elementary properties of the wave equation.  

Let $G$ be a connected real Lie group with a left-invariant
Riemannian distance function $d_G$, radius function $r(g)=d_G(e,g)$, and let $\dd g$ be its volume
measure, a left Haar measure. Choose an orthonormal basis
$X_1,\ldots,X_n$ at $e$ and denote the associated left-invariant
fields by the same letters:
\[
  X_j f(g)=\left.\frac{d}{dt}\right|_{t=0}f(g\exp(tX_j)).
\]
We consider the Laplace--Beltrami operator
\[
 \Delta_G=-\mathrm{div}\,\mathrm{grad}
     =\sum_{j=1}^n X_j^*X_j
     =-\sum_{j=1}^n X_j^2+
       \sum_{j=1}^n\mathrm{tr}(\mathrm{ad}\,X_j)X_j,
\]
which defines a nonnegative self-adjoint operator on $L^2(G)$.

\subsection{Complex tube domains}\label{subsec:complex tube domains}
Suppose first that $G$ is embedded as a real form in its universal
complexification $G_\C$. Let $(\pi,E)$ be a representation on a
complex locally convex space and consider the orbit map
$f(g)=\gamma_v(g):=\pi(g)v$. If $f$ has a holomorphic extension $F$ to a
neighbourhood $V$ of the identity in $G_\C$, equivariance gives an
extension near every real point $g$. On $gV$ it is given by
\[
                         gz\longmapsto\pi(g)F(z).
\]
Indeed, for real $z$ this is just $f(gz)=\pi(g)f(z)$.
For a small real change of center $b$, the same identity gives
$F(bz)=\pi(b)F(z)$ by holomorphic continuation from real $z$.
After shrinking $V$, the translated extensions thus agree on
overlaps. Their natural domain is the left $G$-invariant tube
$GV=\bigcup_{g\in G}gV$. The domain is invariant and the extension
is equivariant. This argument applies to any $G$-equivariant map
$G\to E$ with a holomorphic germ at the identity and uses only the
action of the real group on $E$.

To construct such a tube for a general $G$, we need only the local
complex Lie group with Lie algebra $\g_\C$. In this local group the
map
\[
                         (b,Y)\longmapsto b\exp(iY),
       \qquad b\in G\ \text{near }e,\quad Y\in\g\ \text{near }0,
\]
has differential $(X,Y)\mapsto X+iY$ at $(e,0)$ and hence gives
local polar coordinates. Take a sufficiently small ball $B$ about
zero in $\g$. On $G\times B$ use the chart at $g$ that sends
$(gb,Y)$ to $b\exp(iY)$. A change of center from $g$ to $gc$, with
$c$ real and near $e$, changes this coordinate by local left
multiplication by $c^{-1}$, which is holomorphic. These charts give
$G\times B$ a complex structure in which $G\times\{0\}$ is totally
real of maximal dimension and left translation on the first factor
is biholomorphic. For $V=\exp(B)\exp(iB)$ we again write $GV$ for this tube. In this model
the extended orbit is simply
\[
                       (g,Y)\longmapsto\pi(g)F(\exp(iY)).
\]
The change-of-center formula above gives its holomorphy in each
chart, i.e. $F\in \cO(GV, E)$ and $F$ is $G$-equivariant.

For an orbit map there is only one complex translation parameter from the right.
Our concern below is also with complex valued convolution kernels $\kappa: G\to \C$ which admit two-sided holomorphic extensions. By this we mean, 
that for any fixed real center
$g$ we can continue the map $(s,t)\mapsto\kappa(sgt)$ to two independent complex parameters in $U\times U$ for $U$ small, and $U$ does not depend on $g$. If $G$ is embedded in a complexification, $UGU$ denotes the open product domain therein. In general we use the same notation locally: $\kappa\in\cO(UGU)$ means that the two-sided extensions in the parameters $(s,t)$ exist on $U\times U$ at every real center $g$, with the germs determined by their real restrictions. The estimates below are expressed entirely in these parameters.

\subsection{Convolution algebra}

For $\alpha>0$ the analogue of $\cA^{\mathrm{dexp}}_{\delta,\alpha}$ on a Lie group is 
\begin{equation}\label{eq:group-Adexp-stage}
 \cA^{\mathrm{dexp}}_{U,\alpha}(G)
 =\left\{\kappa\in \cO(UGU)\mid 
    p_{N,Q}(\kappa)<\infty\quad(N>0,\ Q\Subset U)
   \right\},
\end{equation}
where
\[
 p_{N,Q}(\kappa)
 =\sup_{g\in G,\ s,t\in Q} e^{N e^{\alpha r(g)}}|\kappa(sgt)|.
\]
Set
\begin{equation}\label{eq:group-Adexp-union}
 \cA^{\mathrm{dexp}}(G)=
 \bigcup_{\alpha>0}\ \bigcup_{U}
 \cA^{\mathrm{dexp}}_{U,\alpha}(G).
\end{equation}
The union over $U$ is taken over sufficiently small identity
neighbourhoods.  Unlike $\cA^{\mathrm{dexp}}_{U,\alpha}(G)$, the inductive limit $\cA^{\mathrm{dexp}}(G)$ does not depend on the metric. We also note that $\cA^{\mathrm{dexp}}(G)$ is contained in the algebra $\cA(G)$ of superexponentially decaying functions introduced in \cite{GKL}.

\begin{remark}
For every Lie group $G$ the constructions below show that $\bigcup_{U}
 \cA^{\mathrm{dexp}}_{U,\alpha}(G) \neq \{0\}$ for every $\alpha>0$ and, in particular, $\cA^{\mathrm{dexp}}(G) \neq \{0\}$.
\end{remark}

\begin{proposition}\label{prop:group-Adexp-algebra}
The space $\cA^{\mathrm{dexp}}(G)$ is a convolution algebra.  More precisely, if
$\kappa_j\in\cA^{\mathrm{dexp}}_{U_j,\alpha_j}(G)$, $j=1,2$, then, after shrinking to a common neighbourhood $V$ of the identity, one has
\[
 \kappa_1*\kappa_2 \in \cA^{\mathrm{dexp}}_{V,\beta}(G), \qquad \beta=\frac12\min\{\alpha_1,\alpha_2\}.
\]
\end{proposition}

\begin{proof}
Put $\gamma=\min\{\alpha_1,\alpha_2\}$.  For real $s,t$ a real left translation in the convolution integral gives
the formula below. For complex $s,t$ its right side defines the continuation:
\begin{equation}\label{eq:group-holomorphic-convolution}
 (\kappa_1*\kappa_2)(sgt)
 =\int_G \kappa_1(sx)
         \kappa_2(x^{-1}gt)\dd x .
\end{equation}
The estimates below give an integrable majorant locally uniformly in
the parameters, hence continuity and holomorphy in the indicated variables.

The triangle inequality gives
\[
 r(g)\leq r(x)+r(x^{-1}g),
\]
and therefore
\[
 \max\{r(x),r(x^{-1}g)\}\geq \frac12r(g).
\]
Using the defining estimates with a sufficiently large constant in place
of $N$, one obtains
\begin{align*}
 |\kappa_1(sx)\kappa_2(x^{-1}gt)|
 &\leq C_N
 \exp\!\left(-2N e^{\gamma r(x)}-2N e^{\gamma r(x^{-1}g)}\right)\\
 &\leq C_N e^{-N e^{(\gamma/2)r(g)}}
 \exp\!\left(-N e^{\gamma r(x)}-N e^{\gamma r(x^{-1}g)}\right).
\end{align*}
A Lie group has at most exponential volume growth with respect to a
left-invariant Riemannian metric, so
\[
 \int_G e^{-N e^{\gamma r(x)}}\dd x<\infty.
\]
Integration in \eqref{eq:group-holomorphic-convolution} proves the asserted decay exponent $\beta=\gamma/2$. 
\end{proof}

\subsection{Kernel estimates}



In this subsection we generalize the above constructions from the real line to Lie groups $G$, using the functional calculus of the Laplace-Beltrami operator.

Recall that since the left-invariant metric is complete, $\Delta_G$ is essentially self-adjoint on $C_c^\infty(G)$. By the spectral theorem, every bounded Borel function $m$ on $[0,\infty)$ defines a bounded operator $m\left(\sqrt{\Delta_G}\right)$ on $L^2(G)$, of norm at most $\sup_{\lambda\geq0}|m(\lambda)|$. 

For an even function $h\in L^1(\R)$ we note the following formula for the Fourier transform,
\[
 m(\xi):=\widehat h(\xi)=\int_{\R}h(t)e^{-it\xi}\dd t
        =\int_{\R}h(t)\cos(t\xi)\dd t .
\]
Inserting the last integral into the functional calculus gives
\begin{equation}\label{eq:wave-representation}
 m\left(\sqrt{\Delta_G}\right)=\int_{\R}h(t)\cos\left(t\sqrt{\Delta_G}\right)\dd t ,
\end{equation}
where the integral converges, because
$\|\cos\left(t\sqrt{\Delta_G}\right)\|_{L^2\to L^2}\leq 1$.

The key observation of Cheeger, Gromov and Taylor \cite{CGT} is that the right hand side can be analyzed using techniques from geometric analysis.
Indeed, $u(t)=\cos\left(t\sqrt{\Delta_G}\right)u_0$ solves the wave equation
\[
 \partial_t^2u+\Delta_Gu=0,\qquad u(0)=u_0,\quad\partial_tu(0)=0.
\]
The main property we use is the finite speed of propagation of $u$: if $u_0\in L^2(G)$ has compact support, then
\begin{equation}\label{eq:finite-speed}
 \supp\bigl(\cos\left(t\sqrt{\Delta_G}\right)u_0\bigr)
 \subseteq\{g\in G:d_G(g,\supp u_0)\leq|t|\}.
\end{equation}

We will consider functions $m = \hat{h}$  with $h\in\cA^{\mathrm{dexp}}_{\delta,\alpha}$. By the Paley-Wiener principle \cite{PaleyWiener} the analytic extension of $h$ to a strip of width $\delta$ corresponds to exponential decay of $m$: There is $C>0$ such that
\begin{equation}\label{eq:multiplier-decay}
 |m(\xi)|\leq C e^{-\delta|\xi|},\qquad\xi\in\R .
\end{equation}
Let us briefly explain how this is obtained by shifting the contour in the Fourier integral. Let $\xi\geq0$ and
$0<\delta'<\delta$. The function $z\mapsto h(z)e^{-iz\xi}$ is holomorphic on
$U_\delta$, and \eqref{eq:Adelta-alpha-def} gives
$|h(z)|\leq C_1\exp(-e^{\alpha|\operatorname{Re}z|})$ there. By Cauchy's theorem
its integrals over the segments $[-T,T]$ and $[-T,T]-i\delta'$ differ by the
integrals over the two vertical sides of the rectangle between them, and these
tend to $0$ as $T\to\infty$. Hence the line of integration may be moved from $\R$
to $\R-i\delta'$, where $|e^{-iz\xi}|=e^{-\delta'\xi}$:
\[
 m(\xi)=\int_{\R}h(t-i\delta')e^{-i(t-i\delta')\xi}\dd t
       =e^{-\delta'\xi}\int_{\R}h(t-i\delta')e^{-it\xi}\dd t .
\]
The last integral is bounded by $C=C_1\int_{\R}\exp(-e^{\alpha|t|})\dd t$,
independently of $\xi$ and $\delta'$. Letting $\delta'\to\delta$ gives
\eqref{eq:multiplier-decay} for $\xi\geq0$, and $m$ is even. Thus the width of
the strip on which $h$ is holomorphic corresponds to the rate of exponential decay for $m$.

By \eqref{eq:multiplier-decay} the functions $\lambda^{2j}m(\lambda)$,
$j\in\N_0$, are bounded on $[0,\infty)$, so that all operators
$\Delta_G^{j}\,m\left(\sqrt{\Delta_G}\right)$ are bounded on $L^2(G)$. By elliptic regularity
and Sobolev's embedding theorem, $m\left(\sqrt{\Delta_G}\right)$ therefore maps $L^2(G)$
into $C^\infty(G)$, and $f\mapsto\bigl(m\left(\sqrt{\Delta_G}\right)f\bigr)(e)$ is a
continuous linear form on $L^2(G)$. Let $\kappa_h\in L^2(G)$ be the function
which represents it:
\[
 \bigl(m\left(\sqrt{\Delta_G}\right)f\bigr)(e)=\int_G\kappa_h(y)f(y)\dd y,
 \qquad f\in L^2(G).
\]
Since $m\left(\sqrt{\Delta_G}\right)$ commutes with left translations, the same identity
for the translate $y\mapsto f(xy)$ of $f$ gives
\begin{equation}\label{eq:kernel-formula}
 \bigl(m\left(\sqrt{\Delta_G}\right)f\bigr)(x)=\int_G\kappa_h(x^{-1}y)f(y)\dd y,
 \qquad f\in L^2(G),\quad x\in G .
\end{equation}
In other words, $m\left(\sqrt{\Delta_G}\right)$ has the left-invariant integral kernel
$K_h(x,y)=\kappa_h(x^{-1}y)$, the convolution kernel of
$m\left(\sqrt{\Delta_G}\right)$. The convolution kernel of $\Delta_G^{j}\,m\left(\sqrt{\Delta_G}\right)$ equals $\Delta_G^{j}\kappa_h$, because
$\Delta_G^{j}\,m\left(\sqrt{\Delta_G}\right)f=m\left(\sqrt{\Delta_G}\right)\Delta_G^{j}f$ for
$f\in C_c^\infty(G)$. In particular, $\Delta_G^{j}\kappa_h\in L^2(G)$ for every
$j$, and hence $\kappa_h\in C^\infty(G)$.

If $h$ is real-valued on $\R$, then so is $m$. In this case $m\left(\sqrt{\Delta_G}\right)$
is self-adjoint and commutes with complex conjugation, so that $K_h$ is
real-valued and symmetric. Thus
\begin{equation}\label{eq:kernel-symmetry}
 \kappa_h(x^{-1})=\kappa_h(x)\in\R,\qquad x\in G,
\end{equation}
and \eqref{eq:kernel-formula} takes the form $m\left(\sqrt{\Delta_G}\right)f=f*\kappa_h$.

The identity which defines $\kappa_h$ says that
$\kappa_h=m\left(\sqrt{\Delta_G}\right)\delta_e$, where $\delta_e$ is the Dirac distribution
at the identity. Together with \eqref{eq:wave-representation} we obtain
\begin{equation}\label{eq:kernel-delta}
 \kappa_h=m\left(\sqrt{\Delta_G}\right)\delta_e
        =\int_{\R}h(t)\cos\left(t\sqrt{\Delta_G}\right)\delta_e\dd t.
\end{equation}
Equation \eqref{eq:kernel-delta} is used in the proof of the following theorem to show that $\kappa_h$ inherits the decay of $h$. Formally, by finite speed of propagation $\cos\left(t\sqrt{\Delta_G}\right)\delta_e$ is supported in the closed ball of radius $|t|$ about
the identity $e$. Hence the restriction of $\kappa_h$ to the region $\{r\geq R\}$ only
involves the values $h(t)$ with $|t|\geq R$. To make this rigorous, $\delta_e$ is written in terms of derivatives of $L^2$-functions, to apply the $L^2$ theory of the wave equation. This results in an appropriate analogue of the key kernel estimate from \cite[Theorem~4.2]{GKL}:

\begin{theorem}
\label{thm:group-wave-kernel}
Let $\delta,\alpha>0$, and let
$h\in\cA^{\mathrm{dexp}}_{\delta,\alpha}$ be even and real-valued on
$\R$.  Let $m=\widehat h$,
and denote by $\kappa_h$ the convolution kernel of
$m\left(\sqrt{\Delta_G}\right)$.  Then there is a complex neighbourhood $U$ of the identity $e$ in the tube such that
\begin{equation}\label{eq:group-kernel-membership}
 \kappa_h\in\cA^{\mathrm{dexp}}_{U,\alpha}(G).
\end{equation}

More precisely, there is  $S>0$ such that, for every $N>0$, there is a
constant $C_N>0$ satisfying
\begin{equation}\label{eq:weighted-laplacian-estimate}
 \sup_{g\in G}
 e^{N e^{\alpha r(g)}}
 |\Delta_G^{l}\kappa_h(g)|
 \leq
 C_N(2l)!S^{2l},
 \qquad l\in\N_0.
\end{equation}
\end{theorem}

\begin{proof}
Recall that $\kappa_h$ is smooth, real-valued and symmetric, see \eqref{eq:kernel-symmetry}. We first derive the weighted bounds \eqref{eq:weighted-laplacian-estimate} from the Cauchy inequalities for $h$ and from the wave representation \eqref{eq:kernel-delta}. Then we show that the
holomorphic continuation of $\kappa_h$ retains the same weight.

Fix $0<\rho<\delta/2$. Cauchy's formula and the defining estimates for $h$ imply that for every $M>0$ there is a $C_M>0$ such that
\begin{equation}\label{eq:h-derivative-dexp}
 |h^{(q)}(t)|
 \leq
 C_M q!\rho^{-q}e^{-M e^{\alpha|t|}},
 \qquad t\in\R,\quad q\in\N_0.
\end{equation}
Indeed, on the circle $|z-t|=\rho$ one has
$|\mathop{\mathrm{Re}}\nolimits z|\geq |t|-\rho$, and the harmless factor
$e^{-\alpha\rho}$ is absorbed by using a larger constant in the defining
estimate.  Applying \eqref{eq:h-derivative-dexp} with $2M$ and splitting
the exponential into two factors also gives the tail estimate
\begin{equation}\label{eq:h-tail-dexp}
 \int_{|t|\geq R}|h^{(q)}(t)|\dd t
 \leq
 C_M' q!\rho^{-q}e^{-M e^{\alpha R}},
 \qquad R\geq0.
\end{equation}
Let $n=\dim G$ and choose an integer $k>n/4$.  A local fundamental solution for the elliptic operator $\Delta_G^k$, truncated by a smooth cutoff function near the identity, gives compactly supported functions
$\varphi,\psi\in L^2(G)$ such that
\begin{equation}\label{eq:delta-parametrix}
 \delta_e=\Delta_G^k\varphi+\psi
\end{equation}
in the sense of distributions. The condition $k>n/4$ ensures that the
singularity of $\varphi$ at $e$ is square integrable. Choose $R_0>0$ such that
$\varphi$ and $\psi$ are supported in the ball $B_{R_0}(e)$.

We apply the operator $\Delta_G^{l}\,m\left(\sqrt{\Delta_G}\right)$ to
\eqref{eq:delta-parametrix}. By \eqref{eq:kernel-delta} the left hand side becomes $\Delta_G^{l}\kappa_h$. On the right hand side we obtain $\Delta_G^{k+l}\,m\left(\sqrt{\Delta_G}\right)\varphi+\Delta_G^{l}\,m\left(\sqrt{\Delta_G}\right)\psi$,
and hence
\begin{align}
 \Delta_G^{l}\kappa_h
 &={}
 (-1)^{k+l}
 \int_{\R}h^{(2k+2l)}(t)
 \cos\left(t\sqrt{\Delta_G}\right)\varphi\,\dd t
 \notag\\
 &\quad+
 (-1)^{l}
 \int_{\R}h^{(2l)}(t)
 \cos\left(t\sqrt{\Delta_G}\right)\psi\,\dd t.
 \label{eq:wave-parametrix-formula}
\end{align}
Unlike \eqref{eq:kernel-delta}, this is an identity in $L^2(G)$, since $\varphi,\psi \in L^2(G)$. Using \eqref{eq:finite-speed}, $\cos\left(t\sqrt{\Delta_G}\right)\varphi$ and $\cos\left(t\sqrt{\Delta_G}\right)\psi$ are supported in $\{r\leq R_0+|t|\}$ at time $t$,
so that on the region $\{r\geq R\}$ only the times $|t|\geq R-R_0$ contribute to \eqref{eq:wave-parametrix-formula}. Since
$\|\cos\left(t\sqrt{\Delta_G}\right)\|_{L^2\to L^2}\leq1$, estimate
\eqref{eq:h-tail-dexp} therefore implies that,
for $R\geq 0$,
\begin{align}
 \bigl\|\mathbf 1_{\{r\geq R\}}
 \Delta_G^{l}\kappa_h\bigr\|_{L^2(G)}
 &\leq
 \|\varphi\|_2
 \int_{|t|\geq R-R_0}|h^{(2k+2l)}(t)|\dd t
+ \|\psi\|_2 \int_{|t|\geq R-R_0}|h^{(2l)}(t)|\dd t
 \notag\\
 &\leq
 C_N(2l)!S_0^{2l}e^{-N e^{\alpha R}}.
 \label{eq:weighted-L2-tail}
\end{align}
Here \eqref{eq:h-tail-dexp} is applied with $\max(R-R_0,0)$ in place of $R$.
The fixed shift in $R$, the fixed $k$ and the additional factorials have been absorbed into $C_N$ and $S_0$.

Choose now an integer $s>n/4$.  Uniform local elliptic Sobolev estimates on the
homogeneous Riemannian manifold $G$ give
\begin{equation}\label{eq:uniform-local-sobolev}
 |u(g)|
 \leq C
 \sum_{j=0}^{s}
 \|\Delta_G^j u\|_{L^2(B_2(g))}.
\end{equation}
For every $g\in G$ the ball $B_2(g)$ is contained in $\{r\geq R\}$ with $R=\max(r(g)-2,0)$, and $e^{\alpha R}\geq e^{-2\alpha}e^{\alpha r(g)}$. Applying \eqref{eq:uniform-local-sobolev} to $u=\Delta_G^{l}\kappa_h$ and then \eqref{eq:weighted-L2-tail}, with $Ne^{2\alpha}$ in place of $N$, gives
\[
|\Delta_G^{l}\kappa_h(g)| \leq C_N\sum_{j=0}^{s}(2l+2j)!\,S_0^{2l+2j}\,e^{-Ne^{\alpha r(g)}} .
\]
Since $(2l+2j)!\leq(2l+2s)^{2s}(2l)!$ for $j\leq s$, the finitely many additional powers of $\Delta_G$ are absorbed into a larger constant $S$. This is \eqref{eq:weighted-laplacian-estimate}.

It remains to show that the holomorphic continuation retains the same
weight.  Let $K_h(x,y):=\kappa_h(x^{-1}y)$
be the integral kernel of $m\left(\sqrt{\Delta_G}\right)$, and put $P:=\Delta_{G,x}+\Delta_{G,y}$ on $G\times G$.  Since $m\left(\sqrt{\Delta_G}\right)$ commutes with $\Delta_G$,
its kernel satisfies
\[
 \Delta_{G,x}K_h=\Delta_{G,y}K_h,
 \qquad
 P^{l}K_h=2^{l}\Delta_{G,y}^{l}K_h.
\]
Consequently, \eqref{eq:weighted-laplacian-estimate}, applied on fixed
product balls and with a larger value of $N$ to compensate for the bounded
variation of $d_G(x,y)$ there, gives
\begin{equation}\label{eq:product-elliptic-powers}
 \|P^{l}K_h\|_{L^2(B_2(x)\times B_2(y))}
 \leq
 C_N(2l)!S_1^{2l}
 e^{-N e^{\alpha d_G(x,y)}}.
\end{equation}

We give the uniform-radius argument, since analyticity at each pair
$(x,y)$ separately would not suffice. Translate a fixed real analytic
product chart to $(x,y)$ and denote its coordinate domain by $B$,
with center $0$. In all these charts $P$ is the same operator.
Write $u$ for the pullback of $K_h$ and
$M=C_N\exp(-N e^{\alpha d_G(x,y)})$. Shrinking $B$ once,
\eqref{eq:product-elliptic-powers} gives
$\|P^j u\|_{L^2(B)}\le M(2j)!S_1^{2j}$, with the fixed chart
density absorbed in the constant.

Take $T>0$ with $TS_1<1/2$. On the fixed cylinder
$D=B\times(-T,T)$ put
\[
             H(b,t)=\sum_{j\ge0}\frac{t^{2j}}{(2j)!}P^ju(b).
\]
This series converges uniformly in $t$ with values in $L^2(B)$,
and $\|H\|_{L^2(D)}\le C M$. Termwise differentiation on smaller
intervals, testing spatial derivatives on compactly supported test
functions, gives $(P-\partial_t^2)H=0$ and $H(\cdot,0)=u$.
Since $P$ is the positive Laplacian, this
extended operator is elliptic.

We now use that \(P-\partial_t^2\) is the positive Laplacian of the
product metric on \(G\times G\times\R\). In the fixed translated
chart, choose concentric metric balls \(B_{2b}\Subset D\) and
\(B_b\) about the origin. The distributional solution \(H\) is
smooth by interior elliptic regularity. Let \(Y_1,\ldots,Y_m\) be
the right-invariant fields of a basis on the two spatial factors,
in this chart. Their flows are left translations, hence isometries.
Thus each \(Y_i\) commutes with the product Laplacian, and every
word in the \(Y_i\) applied to \(H\) is again harmonic.

For a harmonic function \(v\) on \(B_R\), testing its equation
against \(\eta^2\bar v\), with \(\eta=1\) on \(B_r\) and
\(|\nabla\eta|\le C/(R-r)\), gives
\[
 \|\nabla v\|_{L^2(B_r)}
       \le \frac{C}{R-r}\|v\|_{L^2(B_R)}
       \qquad (b\le r<R\le 2b).
\]
The fields \(Y_i\) have bounded length on the fixed ball, so the
same estimate holds for \(Y_i v\). For a word of length \(k\ge1\),
divide the gap from \(2b\) to \(b\) into \(k\) equal parts and
iterate. This gives
\[
 \|Y_{i_1}\cdots Y_{i_k}H\|_{L^2(B_b)}
        \le (Ck/b)^k\|H\|_{L^2(B_{2b})}.
\]
Apply the fixed interior pointwise estimate for harmonic functions
on \(B_b\) to the last word. Since \(k^k\le e^k k!\) and
\(\|H\|_{L^2(D)}\le CM\), we obtain, including \(k=0\),
\begin{equation}\label{eq:mixed-factorial-estimate}
 \bigl|(Y_{i_1}\cdots Y_{i_k}H)(0,0)\bigr|
                  \le C M A^k k! .
\end{equation}
All balls, fields and constants here belong to the fixed model chart. Only \(M\) carries the dependence on the center and weight.

Use ordered exponential coordinates on the spatial product.
Derivatives at zero in these coordinates are ordered words in the
\(Y_i\): this follows by successively differentiating the one-parameter
left translations. The Taylor series of \(u=H(\cdot,0)\) is thus
bounded on a polydisc of radius \(\rho\) by
\(CM\sum_{k\ge0}(mA\rho)^k\). It represents \(u\) on a smaller
real neighbourhood: indeed the same interior argument on slightly
smaller balls bounds all words uniformly at nearby points, so that
successive one-variable Taylor expansions along the flows have
remainders tending to zero. Fixing \(mA\rho<1\) and shrinking once
if necessary gives a holomorphic extension bounded by \(C'M\).

Use the charts centered at $(e,g)$. In their translated coordinates
the pair $(s^{-1},gt)$ stays in the preceding polydisc for
$s,t$ in one fixed neighbourhood $U$, independent of $g$ and $N$.
Substituting this pair gives the continuation of
$\kappa_h(sgt)=K_h(s^{-1},gt)$ from real $s,t$. In particular
\begin{equation}\label{eq:complex-kernel-weight}
 \sup_{s,t\in U}|\kappa_h(sgt)|
       \le C'_N\exp(-N e^{\alpha r(g)}).
\end{equation}
The Taylor coefficients vary continuously with the real center and the
series converges locally uniformly, so the extension is also continuous
in $g$. This proves \eqref{eq:group-kernel-membership} in the sense of \eqref{eq:group-Adexp-stage}.
\end{proof}

\section{Stepwise bounded representations}

In this section we investigate (continuous) representations of a connected Lie group $G$ on inductive limits $E=\varinjlim E_n$ which preserve the inductive structure of $E$ in a way to be described. Then, under natural assumptions, we show that the analytic vectors $E^\omega$ are given stepwise.
We start with a brief recall on inductive limits. 

\subsection{Inductive limits} Locally convex spaces are assumed to be Hausdorff and for a locally convex space $E$ we write $\cP(E)$ for the convex cone of continuous seminorms on $E$.

By an {\it embedding spectrum}  we understand a countable increasing family of locally convex spaces 

\[
    E_1\hookrightarrow E_2\hookrightarrow\cdots
\]
with continuous injective connecting maps. We form  
\[
    E=\indlim E_n= \bigcup_{n} E_n
\]
and say that the (locally convex) inductive limit exists (as a locally convex space) provided that the finest locally convex topology for which all inclusions $E_n \hookrightarrow E $ are continuous is Hausdorff. In order that the limit exists 
we typically need assumptions on the embedding spectrum. The following standard terminology is useful. 

\begin{definition} \begin{enumerate}
\item If $E,F$ are Banach spaces, then a linear continuous map 
$T: E\to F$ is called {\it weakly compact} provided that $T$ maps bounded sets to relatively weakly compact subsets of $F$, i.e. if $B\subset E$ is bounded, then the closure of $T(B)$ in $(F, \sigma(F, F'))$  is compact. 
\item  An embedding spectrum is called weakly compact if all $E_n$ are Banach and all connecting maps $E_n\to E_{n+1}$ are weakly compact. 
\item An embedding spectrum for which $E=\indlim E_n$ exists is called \emph{regular} if every bounded
subset of $E$ is contained and bounded in some $E_n$.
\end{enumerate} 
\end{definition} 
\begin{remark} \label{rmk reflexive} By the Banach-Alaoglu theorem every continuous linear map $T: E\to F$  between Banach spaces is weakly compact if $F$ is reflexive. \end{remark}

We use the criterion of \cite[Satz 25.19]{MV}. 
\begin{proposition} \label{prop MV} Let $(E_n)_{n\in \N} $ be a weakly compact embedding spectrum of Banach spaces. Then $\indlim E_n$ exists and is regular, 
complete, reflexive, bornological and the strong dual of a Fr\'echet space (i.e. of type (DF)). 
\end{proposition} 

\subsection{Stepwise representations of at most double-exponential growth} By a representation of $G$ we understand 
a continuous linear action $G\times E \to E$ of $G$ on some locally convex space. Sometimes we use the symbol $\pi$ to denote the action, i.e. write $\pi(g)v=g\cdot v$, and apply the more careful notation 
$(\pi, E)$ instead of $E$ to describe the representation on $E$.

\begin{definition} \label{def step bounded} Let $(E_n)$ be an embedding spectrum for which $E=\indlim E_n$ exists. Then a linear action $G\times E\to E$ is called {\it stepwise} provided for all $n\in \N$ we have $G\cdot E_n \subset E_{n+1}$ and the restricted action map $G\times E_n \to E_{n+1}$ is continuous. 
\end{definition} 

\begin{lemma} Let $(E_n)_{n\in\N}$ be an embedding spectrum for which $E=\indlim E_n$ exists and let $(\pi,E)$ be a stepwise linear action of $G$. 
Then the action is continuous, i.e. $(\pi,E)$ is a representation of $G$. 
\end{lemma}
\begin{proof} From Definition \ref{def step bounded} it follows that for every $v\in E$, the orbit map $\gamma_v: G\to E,\, g\mapsto \pi(g)v$ is continuous. Thus we remain with the verification that the action is locally equicontinuous, that is, for any open convex neighbourhood $V\subset E$ of $0$ and compact subset $Q\subset G$ there exists an open neighbourhood $U\subset E$ of $0$ such that $\pi(Q)(U)\subset V$. The construction of $U$ goes as follows. Note that $V_n:=V\cap E_n$ is open as $E_n \to E$ is continuous. By the continuity of $G\times E_{n} \to E_{n+1}$ and the compactness of $Q$ we find an open absolutely convex neighbourhood 
$U_{n}\subset E_n$ such that $\pi(Q)(U_n)\subset V_{n+1}$.  Let $U\subset E$ be the convex hull of  $\cup U_n$. By definition $U$ is open in $E=\indlim E_n$ and by construction we have $\pi(Q)(U)\subset V$. 
\end{proof} 

A positive function $w: G \to \R_{>0}$ is called {\it of at most double-exponential growth} iff there exist $C,\alpha >0$ such that $w(g) \leq C e^{e^{\alpha r(g)}}$ for all $g\in G$.
\begin{definition} \label{def super bounded} A stepwise representation $(\pi,E)$ is called {\it of at most double-exponential growth} if for all $n\in \N$ there exists a function of at most double-exponential growth $w_n$ such that for all $p_{n+1}\in \cP(E_{n+1})$ there exists $q_n\in \cP(E_n)$ such that 
\[ p_{n+1} (g\cdot v) \leq w_n(g) q_n(v) \qquad (g\in G, v\in E_n).\]
\end{definition}

 \begin{remark} 
A representation $E$ of $G$ is called of {\it moderate growth}  provided that $E$ is a Fr\'echet space and for all $p\in \cP(E)$ there exists a $q\in \cP(E)$ and an $n>0$ such that $p(g\cdot v) \leq e^{n r(g)}q(v)$. As $e^{nr(g)}\ll e^{e^{r(g)}}$ 
moderate growth representations are stepwise of at most double-exponential growth which becomes apparent if we put $E_1=E_2=\ldots=E$. 
\par  It is a well-known consequence of the uniform boundedness principle that every Banach representation is of moderate growth.
\end{remark}

\subsection{Stepwise analytic vectors and analytic factorization}

Let $U\subset \R^d$ be an open set, and let $E$ be a locally convex space. Then we call a map $f: U \to E$ {\it (real) analytic} provided that for every $x_0\in U$ there exists an $R>0$ such that the cube $Q(x_0,R):=\prod_{i=1}^d (x_0^i-R,x_0^i+R)$ is contained in $U$  and $f|_{Q(x_0,R)}$ has a locally absolutely convergent power series expansion 
\[ f(x) = \sum_{\alpha \in \N_0^d}  a_\alpha (x-x_0)^\alpha \qquad (x\in Q(x_0,R))\]
meaning that all sums are convergent and for all $0<r<R$ and  $p\in \cP(E)$ one has 
\[\sum_{\alpha} p(a_\alpha) r^{|\alpha|}<\infty.\]
The latter condition is equivalent to 
\[ B_r(f,x_0)= \{ a_\alpha r^{|\alpha|}\mid \alpha \in \N_0^d \} \]
is bounded in $E$ for all $0<r<R$. 
As the definition of analyticity is local it provides us with a notion of analyticity for maps $f:M\to E$ for all real analytic manifolds $M$.
 
\begin{remark} In the context of real analytic maps it is often convenient to assume that $E$ is complete for then $f$ being real analytic means that it has a local holomorphic extension. More precisely, let 
$P(x_0,R):= \prod_{i=1}^d \{ |z^i - x_0^i| <R\}\subset \C^d$ be the polydisc extending the cube $Q(x_0,R)$. Then $f$ analytic and the completeness $E$ imply that the power series converges on $P(x_0,R)$ and thus
$f|_{Q(x_0,R)}$ extends to a holomorphic map $P(x_0,R)\to E$. Without completeness assumptions this is false. \end{remark}

\begin{lemma}\label{lemma:analytic factorization}
Let $E=\indlim E_n$ 
be a regular limit of complete locally convex spaces, and let $U\subseteq\R^d$ be open. If
$f:U\to E$ is analytic, then for every $x_0\in U$ there exist a neighbourhood
$V\subseteq U$ of $x_0$ and an index $n$ such that
\[
    f(V)\subseteq E_n
\]
and $f|_V:V\to E_n$ is analytic.
\end{lemma}

\begin{proof}
After translating coordinates, suppose $x_0=0$. Locally we have an absolutely convergent expansion 
\[
    f(x)=\sum_{\alpha\in\N_0^d}a_\alpha x^\alpha.
\]
By definition for some $R>0$ the set
\[
    B:=\{R^{|\alpha|}a_\alpha\mid \alpha\in\N_0^d\}
\]
is bounded in $E$. By regularity it is contained and bounded in one
$E_n$. Thus for all $p\in \cP(E_n)$ there exists a $C>0$ such that 
\[
    p(a_\alpha) \leq CR^{-|\alpha|}.
\]
Since $E_n$ is complete, the power series therefore converges absolutely in $E_n$ on cube $Q(0,r)$ for $r<R$.
\end{proof}

If $(\pi, E)$ is a representation of $G$ on a locally convex space $E$, then we call $v\in E$ {\it analytic} provided that the orbit map 
$$\gamma_v: G \to E, \ \ g\mapsto \pi(g)v$$ 
is analytic. The analytic vectors form a linear subspace of $E$ which is denoted by $E^\omega$. If $E$ is complete, then by our discussion in Subsection \ref{subsec:complex tube domains} a vector $v$ is analytic if and only if its orbit map 
$\gamma_v$ 
extends holomorphically to a $G$-equivariant map on some tube domain $GV$.

In the following $(\pi, E)$ is a stepwise representation on a regular embedding spectrum $E=\indlim E_n$  of complete locally convex spaces.

Define
\[
    E_n^\omega:=
    \left\{
       v\in E_n\mid 
       g\mapsto\pi(g)v
       \text{ is analytic with values in }E_{n+1}
    \right\}.
\]

We now establish the following analytic factorization principle:
\begin{proposition}\label{prop:analytic factorization} Let $(\pi,E)$ be a stepwise representation on a regular embedding spectrum $E=\indlim E_n$ of complete spaces. Then 
$$E^\omega = \bigcup_{n\in \N} E_n^\omega.$$
\end{proposition}

\begin{proof} Since the inclusion $E_{n+1} \to E$ is continuous, it follows that $E_n^\omega \subset E^\omega$. On the other hand Lemma \ref{lemma:analytic factorization} implies that for every 
$v\in E^\omega$ there exists an open neighbourhood $U$ of $\id$ in $G$ and an $n\in \N$ such that $\gamma_v(U)\subset E_n$ and $\gamma_v|_U: U \to E_n$ is analytic. 
Note that orbit maps are equivariant, i.e. $\gamma_v(g_0g)=\pi(g_0)\gamma_v(g)$ for all $g_0\in G$. Now, since $\pi(g_0):E_n\to E_{n+1}$ is continuous linear, continuous linear maps preserve analyticity, and analyticity is local
 it follows that 
$\gamma_v: G\to E_{n+1}$ is analytic.  
\end{proof}

\section{Stepwise representations modelled on homogeneous spaces} 
\label{sec:homogeneous}

In this section we discuss our main example of stepwise representation of at most double-exponential growth. They are limits of weighted $L^p$-spaces on homogeneous spaces. We begin with a recall on the large scale geometry of homogeneous spaces.

\subsection{Homogeneous spaces and their weighted geometry}

Let $G$ be a finite-dimensional Lie group and let $H\subseteq G$ be a
closed subgroup. Put
\[
    X=G/H,
    \qquad
    o=H\in X.
\]
The group $G$ acts transitively on $X$ by left translation:
\[
    g\cdot (xH):=gxH.
\]

We assume throughout that $X$ admits a nonzero $G$-invariant Radon
measure $\mu_X$. Equivalently, the modular functions $\delta_G$ and $\delta_H$ of $G$ and $H$
satisfy
\begin{equation}
    \delta_G|_H=\delta_H.
    \label{eq:modular-condition}
\end{equation}
See, for example, \cite[Ch. VII § 8, Th.3]{BourbakiIntegration}.

The invariant measure is unique up to multiplication by a positive
constant. If $H=\Gamma$ is a lattice, then $\mu_X(X)<\infty$, and we
usually normalize it by
\[
    \mu_X(X)=1.
\]

\subsubsection{A quotient length and quotient height}

Recall our left-invariant Riemannian metric $d$ on $G$ and the function $r(g):=d(g,\id)$. 

The radius function $r$ satisfies the subadditivity and symmetry relations, i.e. for all $g,h\in G$ one has 
$$
    r(gh)
    \leq r(g)+r(h)
    \qquad\hbox{and}\qquad 
    r(g^{-1})
    =r(g).
$$

We exponentiate $r$ 
\[
   w_G(g):=e^{r(g)}
\]
to obtain a \emph{weight} on $G$, that is a locally bounded positive function which is submultiplicative 
$$
    w_G(gh)\leq w_G(g)w_G(h)\qquad(g,h\in G).$$

Companion radius and weight (or height) functions on $X$ are defined by 
\begin{equation}
    r_X(gH)
    :=
    \inf_{h\in H}r(gh)
        \label{eq:quotient-length}
\end{equation}
and
$$ w_X(x):=e^{r_X(x)}\qquad (x\in X).$$

The function $r_X$ measures the distance of a coset from the base
point $o=H$. It is the quotient length associated with $d$.
Constructions of this type are standard in the metric geometry of
locally compact groups and homogeneous spaces; see
\cite[Chapters~2--4]{CornulierDeLaHarpe}. The exponential
$w_X=e^{r_X}$ is often called a quotient scale or quotient
height.
We now collect two standard facts about $r_X$ and its interplay with $r$. For readability we insert the short proofs. 
We first record the basic properties of $r_X$.

\begin{lemma}
The function $r_X$ is continuous, nonnegative, and
proper. Moreover,
\[
    r_X(x)=0
    \quad\Longleftrightarrow\quad
    x=o.
\]
\end{lemma}

\begin{proof} For $k\in G$ and $x=gH$, subadditivity gives
$r_X(kx)\leq r(k)+r_X(x)$.
Replacing $x$ by $kx$ and $k$ by $k^{-1}$ thus yields 
\[
    r_X(x)
    \leq
    r(k)+r_X(kx).
\]
It follows that 
\begin{equation}
    |r_X(kx)-r_X(x)|
    \leq r(k)
    \label{eq:quotient-length-lipschitz}
\end{equation} 
and continuity of $r_X$ is established.

Because $H$ is closed and $d$ is proper, the infimum in
\eqref{eq:quotient-length} is attained. Hence $r_X(gH)=0$ exactly
when $gH=H$.

Let $q:G\to G/H$ be the quotient map. If $B_R=\{g\in G\mid r(g)\leq R\}$,
then
\[
    \{x\in X\mid r_X(x)\leq R\}=q(B_R).
\]
The set $B_R$ is compact by properness of $d$, and hence $q(B_R)$ is
compact. Thus $r_X$ is proper.
\end{proof}
The same inequality controls the change of height under translation. 

\begin{lemma}\label{lemma:X-distortion}
For all $g\in G$ and $x\in X$,
\begin{equation}
    r_X(x)-r(g)
    \leq
    r_X(gx)
    \leq
    r_X(x)+r(g).
    \label{eq:quotient-length-comparison}
\end{equation}
Equivalently,
\begin{equation}
    \frac{w_X(x)}{w_G(g)}
    \leq
    w_X(gx)
    \leq
    w_G(g)w_X(x).
    \label{eq:quotient-height-comparison}
\end{equation}
\end{lemma}

\begin{proof}
The upper bound follows from $r_X(gx)\leq r(g)+r_X(x)$.
Applying this inequality to $g^{-1}$ and $gx$ gives
\[
    r_X(x)
    \leq
    r(g^{-1})+r_X(gx)
    =
    r(g)+r_X(gx),
\]
which proves the lower bound. Exponentiation gives
\eqref{eq:quotient-height-comparison}.
\end{proof}

\begin{remark}
It is important to distinguish the two weights:
\[
    w_X:X\longrightarrow[1,\infty)
\]
measures escape to infinity in the homogeneous space, whereas
\[
    w_G:G\longrightarrow[1,\infty)
\]
controls the growth of the translating operators. The stepwise bounds
will involve $w_G(g)$, not $w_X(gH)$.
\end{remark}

\subsection{\texorpdfstring{Stepwise representations on weighted Banach spaces on $X=G/H$}{Stepwise representations on weighted Banach spaces on X=G/H}}

We fix $1<p<\infty$ and set for $n\geq1$

\[
    E_n(X) =
    L^p\left(
       X,e^{-w_X(x)^n}\,d\mu_X(x)
    \right)
\]
with norm
\[
    \|f\|_{E_n(X)}^p
    =
    \int_X |f(x)|^pe^{-w_X(x)^n}\,d\mu_X(x).
\]

Since $w_X(x)\geq1$, we have $e^{-w_X(x)^{n+1}}\leq e^{-w_X(x)^n}$.
Consequently, the inclusion $E_n(X)\hookrightarrow E_{n+1}(X)$ 
is contractive, i.e.
\[
    \|f\|_{E_{n+1}(X)}\leq\|f\|_{E_n(X)}\, .
\]
As all $E_n(X)$ are reflexive Banach spaces Proposition \ref{prop MV} applies in view of Remark \ref{rmk reflexive} and gives the following result. 

\begin{lemma} \label{lemma:E limit nice} The inductive limit  $E(X)=\indlim E_n(X)$ exists and is regular, complete and reflexive. 
\end{lemma}

For $f$ a function on $X$ let 
\[
    (L(g)f)(x)=f(g^{-1}x)
    \qquad
    (g\in G,x\in X).
\]
This is usually called the quasi-regular representation of $G$ on
$G/H$. Since $\mu_X$ is $G$-invariant, it restricts to an isometric 
representation on the unweighted space $L^p(X,\mu_X)$.

Next we show that $L$ defines a stepwise representation of at most double-exponential growth on $E(X)$.

For $n\geq1$ and $a\geq1$, put
\begin{equation}\notag
    M_n(a)
    :=
    \sup_{t\geq1}
    \left(
       t^n-a^{-(n+1)}t^{n+1}
    \right).
\end{equation}
 The critical point in $t$ of $t\mapsto t^n-a^{-(n+1)}t^{n+1}$ is $t_*=\frac{n}{n+1}a^{n+1}$ and thus 

\begin{equation}\notag
    M_n(a)
    =
    \begin{cases}
       1-a^{-(n+1)}
       &\hbox{for $1\leq a^{n+1}\leq\frac{n+1}{n}$},\\[6pt]
       \frac{n^n}{(n+1)^{n+1}}a^{n(n+1)}
       &\hbox{for $a^{n+1}\geq\frac{n+1}{n}$.}\\[6pt]
    \end{cases}
    \end{equation}
In particular,
\begin{equation}
    M_n(a)
    \leq
    \frac{n^n}{(n+1)^{n+1}}a^{n(n+1)}.
    \label{eq:Mn-simple}
\end{equation}
With the following two Lemmas we establish that $(L, E(X))$ is a stepwise representation of at most double-exponential growth. 

\begin{lemma}\label{lemma:step bound}
For every $g\in G$, $n\geq1$, and
$f\in E_n(X)$, 
\begin{equation}
    \|L(g)f\|_{E_{n+1}(X)}
    \leq
    \exp\left(
       \frac1pM_n(w_G(g))
    \right)
    \|f\|_{E_n(X)}.
    \label{eq:quotient-L2-exact}
\end{equation}
Consequently, with $C_n=\frac{n^n}{p(n+1)^{n+1}}$ we have 
\begin{equation}
    \|L(g)f\|_{E_{n+1}(X)}
    \leq
    \exp\left(C_n      w_G(g)^{n(n+1)}
    \right)
    \|f\|_{E_n(X)}.
    \label{eq:quotient-L2-simple}
\end{equation}
\end{lemma}

\begin{proof}
Invariance of $\mu_X$ gives
\[
\begin{split}
    \|L(g)f\|_{E_{n+1}(X)}^p
    &=
    \int_X
       |f(g^{-1}x)|^p e^{-w_X(x)^{n+1}}
       \,d\mu_X(x)\\
    &=
    \int_X
       |f(y)|^p e^{-w_X(gy)^{n+1}}
       \,d\mu_X(y).
\end{split}
\]
By \eqref{eq:quotient-height-comparison} we have $w_X(gy)\geq w_G(g)^{-1}w_X(y)$.
With $a=w_G(g)$ we thus obtain that 
\[
\begin{split}
    \|L(g)f\|_{E_{n+1}(X)}^p
    &\leq
    \int_X |f(y)|^p
    \exp\left(
       -a^{-(n+1)}w_X(y)^{n+1}
    \right)\,d\mu_X(y)\\
    &\leq
    \exp\bigl(M_n(a)\bigr)
    \|f\|_{E_n(X)}^p.
\end{split}
\]
Taking $p$-th roots proves \eqref{eq:quotient-L2-exact}.
Estimate \eqref{eq:quotient-L2-simple} follows from
\eqref{eq:Mn-simple}.
\end{proof}

\begin{lemma}\label{lemma:step bound 2} For all $n\in \N $ the action $G \times E_n(X)\to E_{n+1}(X)$ is continuous. 

\end{lemma}

\begin{proof}
Let $f\in E_n(X)$. Choose $\varphi\in C_c(X)$ close to $f$ in
$E_n(X)$. On a fixed compact subset $Q\subset G$, the
stepwise estimate gives  
\begin{equation} \label{eqcont}
    \sup_{g\in Q}
    \|L(g)u\|_{E_{n+1}(X)}
    \leq
    C\|u\|_{E_n(X)}\qquad (u\in E_n(X)).
\end{equation} 
Therefore for fixed $g,g_0\in Q$ 
\[
\begin{split}
    \|L(g)f-L(g_0)f\|_{E_{n+1}(X)}
    &\leq
    2C\|f-\varphi\|_{E_n(X)}
    +\|L(g)\varphi-L(g_0)\varphi\|_{E_{n+1}(X)}
\end{split}
\]
For $\varphi\in C_c(X)$,
\[
    \|L(g)\varphi-L(g_0)\varphi\|_{E_{n+1}(X)}
    \longrightarrow0
    \qquad(g\to g_0).
\]
Thus every orbit map is continuous. Together with the equicontinuity stated in \eqref{eqcont} the asserted continuity follows. 

\end{proof}

\subsection{\texorpdfstring{The analytic vectors $E(X)^\omega$}{The analytic vectors E(X)}}
In view of Lemma \ref{lemma:E limit nice} the assumptions of the analytic factorization principle from Proposition \ref{prop:analytic factorization} are met for $(L,E(X))$ and give the following description. 

\begin{lemma} The analytic vectors of $E(X)=\indlim E_n(X)$ are given stepwise, i.e.,
\[ E(X)^\omega = \bigcup_{n\in \N} E_n(X)^\omega.\]
\end{lemma} 
The concern in this article is not so much with $E(X)$ but with the factorization of its analytic vectors $E(X)^\omega$ under $\cA^\de(G)$. The next Lemma explains why we  suppressed the Lebesgue index $1<p<\infty$
in the notation of $E(X)$.

\begin{lemma}\label{lemma:p independence} The space $E(X)^\omega$ is independent of the Lebesgue index $1<p <\infty$.\end{lemma}
The lemma is a consequence of a stronger comparison result, Proposition \ref{prop:p independence}. To state it we define Banach spaces 
$$F_n(X):=\{ f\in C(X)\mid \|f\|_{F_n(X)}:=\sup_{x\in X} |f(x)| e^{-w_X(x)^n}<\infty\}$$
and form the limit $F(X)=\indlim F_n(X)$. We note the contractive inclusions $F_n(X)\to F_{n+1}(X)$ and the continuous inclusions
$F_n(X) \to E_{n+1}(X)$. The latter implies that  $F(X)\to E(X)$ is continuous and hence the inductive limit $F(X)$ exists 
as a locally convex space. Notice that we cannot apply Proposition \ref{prop MV} directly as $F_n(X)$ is not reflexive. 
As in Lemma \ref{lemma:step bound} we show with $c_n=\frac{n^n}{(n+1)^{n+1}}$ that 
$$\|L(g)f\|_{F_{n+1}(X)}\leq \exp\left(c_n  w_G(g)^{n(n+1)}
 \right)\|f\|_{F_n(X)}\qquad (f\in F_n(X), g\in G).$$
Compactly supported functions are not dense in $F_n(X)$, so the proof of
Lemma \ref{lemma:step bound 2} has to be modified. Let $f\in F_n(X)$, let
$Q\subset G$ be compact and put $A=\max_{g\in Q}w_G(g)$. For $R>0$ choose
$\chi_R\in C_c(X)$ with $0\le\chi_R\le1$ and $\chi_R=1$ on the compact set
$\{r_X\le R\}$. If $(f-\chi_Rf)(y)\neq0$, then $t=w_X(y)>e^R$, and
$w_X(gy)\ge A^{-1}t$ for $g\in Q$ by \eqref{eq:quotient-height-comparison}. Hence
\[
 \sup_{g\in Q}\|L(g)(f-\chi_Rf)\|_{F_{n+1}(X)}
 \le\|f\|_{F_n(X)}\,\sup_{t\ge e^R}\exp\bigl(t^n-A^{-(n+1)}t^{n+1}\bigr),
\]
which tends to $0$ as $R\to\infty$. Since $\chi_Rf\in C_c(X)$, the map
$g\mapsto L(g)(\chi_Rf)$ is continuous in the supremum norm, which dominates the
norm of $F_{n+1}(X)$. Thus $g\mapsto L(g)f$ is a locally uniform limit of
continuous maps $G\to F_{n+1}(X)$ and hence continuous. Together with the norm
estimate this shows that $(L,F(X))$ is a stepwise representation of at most
double-exponential growth.
 According to Lemma \ref{lemma:F(X) regular} below $F(X)=\indlim F_n(X)$ is regular. Hence the analytic factorization principle of Proposition \ref{prop:analytic factorization} applies for $(L,F(X))$ and yields
 $$F(X)^\omega=\bigcup F_n(X)^\omega.$$
Now Lemma \ref{lemma:p independence} follows from the following proposition.
\begin{proposition} \label{prop:p independence}For all $1<p<\infty$ we have $F(X)^\omega=E(X)^\omega$.\end{proposition}

The arguments and techniques which lead to the proof of the proposition are of independent interest and hence incorporated in the running text.

Since $F(X)\to E(X)$ is equivariant, the inclusion 
\begin{equation} \label{eq:FE omega} F(X)^\omega\subset E(X)^\omega\end{equation}
is clear. The opposite inclusion will be deduced from Bernstein's invariant Sobolev Lemma (see \cite{Bernstein}  and \cite[Lemma 4.2]{KS}) which we now recall. 
In order to state it we need the volume weight on $X$. Fix a compact neighbourhood $B$ of $\id$ in $G$. This ensures that $Bx\subset X$ is a compact neighbourhood for every $x\in X$. The {\it volume weight} of $X$ is now defined as 
$${\bf v}(x)=\vol_X(Bx) \qquad (x\in X).$$
The precise form of $B$ is not relevant for our large scale estimates, as different choices of $B$ yield equivalent weights. More formally 
for every compact $\Omega\subset G$ there exists a constant $C=C(\Omega, B)$ with $0<C<1$ such that 
\begin{equation} \label{eq:volume distortion} C {\bf v}(x)\leq {\bf v}(gx)\leq \frac{1}{C} {\bf v}(x) \qquad (g\in \Omega, x\in X).\end{equation} 
For any representation $(\pi,E)$ we let $E^k$ be the subspace of $k$-times continuously differentiable vectors. If we endow $E^k$ with the topology of the $k$-th  Sobolev norms $q_k$, $q\in \cP(E)$, we obtain a locally convex structure on $E^k$ and the $G$-action on $E^k$ gives a representation of $G$ on $E^k$. 
In case $E=L^p(X)$ we write $\|\cdot\|_{p;k}$ for the $k$-th Sobolev norm of the Lebesgue norm $\|\cdot\|_p$. Then Bernstein's invariant Sobolev lemma asserts for every $1\leq p \leq \infty$ and $k>\frac{\dim G}{p}$ that there exists a constant $C=C(B,p)$ such that 

\begin{equation} \label{B-Lemma}|f(x)  | \leq  \frac{C}{{\bf v}(x)^{\frac{1}{p}}}\|f\|_{p;k}\qquad (x\in X, f\in L^p(X)^k).\end{equation} 
It is no loss of generality to assume that $w_X$ is smooth. In fact, if $\phi$ is a non-negative test function on $G$ with $\phi(\id)>0$, then 
\begin{equation} \notag w_X'(x):=(\phi*w_X)(x)=\int_G \phi(g) w_X(g^{-1}x)\, \dd g\end{equation}
defines a smooth positive function with $w_X\asymp w_X'$ by Lemma \ref{lemma:X-distortion}. 

Next we assert
\begin{equation} \label{B2-Lemma}   {\bf v}(x)^{\frac{1}{p}}e^{-\frac{1}{p} w_X(x)^{n+1}} |f(x)| \leq  C \|f\|_{E_n(X);k}\qquad (x\in X, f\in E_n(X)^k)\end{equation} 
where $E_n(X)^k\subset E(X)$ denotes the subspace of functions $f$ for which all left derivatives up to order $k$ are in $E_n(X)$.
This follows from applying \eqref{B-Lemma} to $h=fe^{-\frac1p w_X^{n+1}}$,  the observation that each derivative of $e^{-\frac{1}{p}w_X^{n+1}}$ only costs a polynomial factor $\asymp w_X^n$ and the fact that $w_X^N e^{-\frac{1}{p}w_X^{n+1}}\ll e^{-\frac{1}{p}w_X^{n}}$ for every $N>0$. 
 
The estimate \eqref{B2-Lemma} calls for a bound for ${\bf v}$ from below. 
\begin{lemma}\label{lemma:volume bound} There exist constants $c,C>0$ such that 
$${\bf v}\geq C w_X^{-c}$$
\end{lemma}
\begin{proof}  We choose $\Omega = B = \{ g \in G\mid r(g)\leq 1\}.$ For $g\in G$ we define the word length with respect to $B$ as 
$$\ell(g)=\inf\{ n\in \N \mid g \in B^n\} $$
and recall $\ell(g) \leq \lceil r(g)\rceil$. Then \eqref{eq:volume distortion} gives a constant $0<C<1$ such that 
$${\bf v}(gH)\geq C^{\ell(g)}\qquad (g\in G).$$ 
Hence for $c:=-\log C>0$  we obtain for all $g\in G$ that
$${\bf v}(gH)\geq C^{\ell(g)}= e^{-c \ell(g)}  \geq  C  e^{-c r(g)} =C w_G^{-c}(g).$$ 
Replacing $g$ by $gh$ for $h\in H$ and then taking the supremum yields the assertion.\end{proof}

The bound \eqref{B2-Lemma} together with Lemma \ref{lemma:volume bound} yields for $k>\frac{\dim G}{p} +1$ - the $+1$ comes from the fact that $F(X)$ consists of continuous functions  - a continuous embedding 
\begin{equation} \label{eq:E-F embed} E_n(X)^k \to F_{n+1}(X).\end{equation} 

Let $E(X)^k=\indlim E_n(X)^k $. We recall that one can view $E_n(X)^k$  as a closed subspace of  $E_n(X)^{\times N}= E_n(X)\times \ldots \times E_n(X)$ for 
$N:=\dim \cU_{\leq k} (\g)$. In full precision, let $u_1=\id, u_2, \ldots, u_N$ be a basis of $\cU(\g)_{\leq k}$, then the topological embedding is given by 
\begin{equation}\label{eq:k-embed} E_n(X)^k \to E_n(X)^{\times N}, \quad v \mapsto (dL(u_j)v)_{1\leq j \leq N}.\end{equation}
That the image is in fact closed is derived from the fundamental theorem of calculus for differential maps with values in a complete locally convex space.

As $E_n(X)$ is reflexive and with that also $E_n(X)^{\times N}$,  the standard fact that closed subspaces of reflexive spaces are reflexive yields that $E_n(X)^k$ is reflexive as well. Thus Proposition \ref{prop MV} applies in view of Remark \ref{rmk reflexive} and we deduce that the inductive limit $E(X)^k$ exists as a locally convex space and is regular. 
Likewise $(L, E(X)^k)$ is a stepwise representation of $G$ as each derivative gives at most an additional growth of the action $G\times E_n(X)^k \to E_{n+1}(X)^k$
by $\|\operatorname{Ad}(g)\|^k \leq e^{C r(g)}$ which is absorbed by the super-exponential terms.
The analytic factorization principle now applies and gives 
$$(E(X)^k)^\omega=\bigcup_{n\in\N} (E_n(X)^k)^\omega.$$

 From \eqref{eq:E-F embed} we thus obtain a continuous morphism of representations $E(X)^k \to F(X)$ and thus 
\begin{equation}\label{eq:EkF omega} (E(X)^k)^\omega \subset F(X)^\omega.\end{equation}

Next our concern is with the analytic vectors of $E(X)^k$ in comparison with $E(X)$. In view of the inclusions \eqref{eq:FE omega} and \eqref{eq:EkF omega},  Proposition 
\ref{prop:p independence} will follow from 
\begin{equation} \label{EkE omega} (E(X)^k)^\omega = E(X)^\omega.\end{equation} 
It is clear that $(E_n(X)^k)^\omega\subset E_n(X)^\omega$ and thus $''\subset''$ in \eqref{EkE omega}. The converse inclusion will follow from 
\begin{equation} \label{eq:final squeeze} E_n(X)^\omega\subset\bigl(E_{n+1}(X)^k\bigr)^\omega.\end{equation}
To see that we first note $E_n(X)^\omega\subset E_{n+1}(X)^k$ from the definition of $E_n(X)^\omega$. 
 Next recall that $E_{n+1}(X)^k\subset E_{n+1}(X)^{\times N}$ is a closed subspace via \eqref{eq:k-embed}.
From the definition of $E_n(X)^\omega$ we obtain that for any $u\in\cU(\g)$ and $v\in E_n(X)^\omega$  that 
$$G\to E_{n+1}(X),\quad g\mapsto dL(u)L(g)v= L(g) dL(\operatorname{Ad}(g^{-1})u)v$$
is analytic and \eqref{eq:final squeeze} follows. The proof of Proposition \ref{prop:p independence} is complete.

\begin{lemma}\label{lemma:F(X) regular} The inductive limit $F(X)=\indlim F_n(X)$ is regular. 
\end{lemma}

\begin{proof}
For convenience, extend the norm $\|\cdot\|_{F_n(X)}$ to all of $F(X)$ by
setting $\|f\|_{F_n(X)}=\infty$ when $f\notin F_n(X)$.

Suppose that $B\subseteq F(X)$ is bounded but is not contained and bounded
in any $F_n(X)$.  Then
\[
    \sup_{f\in B}\|f\|_{F_n(X)}=\infty
\]
for every $n$.  We can therefore choose $f_n\in B$ such that
\[
    \|f_n\|_{F_n(X)}>n.
\]

Let $ A_R=\{x\in X\mid  r_X(x)\leq R\}$. Since $A_R$ increases to $X$, we find $R_n\geq 0$ such that
\begin{equation}
    \sup_{x\in A_{R_n}}  |f_n(x)|e^{-w_X^n(x)}> n
    \label{eq:truncated-large}
\end{equation}

Define
\[
    w(x)=
    \sup_{n\geq 1}
    \left(
       \mathbf 1_{A_{R_n}}(x)e^{-w_X(x)^n}
    \right).
\]
and note that for each fixed $k$ there exists $C_k>0$ such that
\begin{equation}
    w(x)\leq C_ke^{-w_X(x)^k} \qquad (x\in X).
    \label{eq:v-domination}
\end{equation}

Next let \[
    q(f)=\sup_{x\in X} |f(x)| w(x)
\]
and observe that for $f\in F_k(X)$ equation \eqref{eq:v-domination} gives
\[
    q(f)\leq C_k \|f\|_{F_k(X)}.
\]
Thus $q$ is continuous on every $F_k(X)$, and hence is a continuous
seminorm on $F(X)$.

On the other hand, by \eqref{eq:truncated-large}, $q(f_n)>n$
and thus $q$ is unbounded on $B$, contradicting the boundedness of $B$.
Therefore $B$ is contained and bounded in some $F_n(X)$.
\end{proof}

\section{Stepwise factorization of analytic vectors}
\label{sec:step-factorization}

Let $(\pi,E)$ be a stepwise representation of at most double-exponential growth on a regular inductive
limit $E=\indlim E_n$ of complete locally convex spaces. For every $n$ let 
$w_n$ be a weight controlling $G\times E_n\to E_{n+1}$
and choose $b_n>0$ such that
$w_n(g)\leq C_n\exp(e^{b_nr(g)})$. For $u\in E_n$ we write
\[
 \Pi(\kappa)u=\int_G\kappa(g)\pi(g)u\dd g
\]
whenever the integral converges in $E_{n+1}$. In particular it does
so for $\kappa\in\cA^{\mathrm{dexp}}_{U,\beta}(G)$ with $\beta>b_n$:
the integral is absolutely convergent in every continuous seminorm,
and $E_{n+1}$ is complete. 

The following stepwise factorization theorem is the main result of this article:
\begin{theorem}\label{thm:group-factorization}
Let $G$ be a connected real Lie group and $(\pi,E)$ a stepwise representation of at most double-exponential growth on a regular inductive
limit $E=\indlim E_n$ of complete locally convex spaces.
For every $n$, $v\in E_n^\omega$, and $\alpha>0$ there are an
identity neighbourhood $U$, kernels
$\kappa_1,\kappa_2\in\cA^{\mathrm{dexp}}_{U,\alpha}(G)$, and
$w\in E_{n+1}^\omega$ such that
\begin{equation}\label{eq:group-factorization}
 v=\Pi(\kappa_1)w+\Pi(\kappa_2)v\qquad\text{in }E_{n+2}.
\end{equation}
The second integral already converges in $E_{n+1}$. One can take
\begin{equation}\label{eq:Ca-vector}
 w=C_av:=\sum_{l\geq0}\frac{a^{2l}}{(2l)!}
                 (\Delta_G^l\gamma_v)(e),
 \qquad \gamma_v(g)=\pi(g)v,
\end{equation}
for sufficiently small $a>0$.
\end{theorem}

The idea for the proof is to substitute $D=\sqrt{\Delta_G}$ for $\xi$ in
\eqref{eq:bezout}. For the scalar kernels of Section~\ref{sec:line},
write $m_j=\widehat{\phi_j}$. The spectral theorem gives
\[
  F=m_1(D)\cosh(aD)F+m_2(D)F,
  \qquad F\in\mathrm{Dom}(\cosh(aD))\subset L^2(G).
\]
Here $\cosh(aD)$ itself need not be bounded. However, the product
symbol $m_1(\xi)\cosh(a\xi)=1-m_2(\xi)$ is bounded.
By Theorem~\ref{thm:group-wave-kernel} the two bounded operators
$m_j(D)$ have rapidly decreasing group kernels. At the identity
their action is integration against $\kappa_j(g)\dd g$.
Our aim is to use this scalar formula for $F(g)=\ell(\pi(g)v)$ for $\ell \in E'$.
Note that such a matrix coefficient need not belong to $L^2(G)$. We first explain
how to use the formula for growing scalar functions, then recover
the vector identity by varying $\ell$.

We shall use the following local estimate both for scalar functions and for the orbit near the identity. In a translated
chart $gV$ the operator has the same coefficients as at $e$, by
left invariance. We note the following local Cauchy inequality:

\begin{lemma}\label{lem:fac11-cauchy}
For a sufficiently small complex coordinate neighbourhood $V$ of $e$
there exist a smaller neighbourhood $V'$ and $S>0$ with the following
property. If $F$ is holomorphic on $gV$ with values in a complete
locally convex space and $p$ is a continuous seminorm, then
\[
 \sup_{z\in gV'}p(\Delta_G^l F(z))
 \leq (2l)!\,S^{2l}\sup_{z\in gV}p(F(z))
 \qquad(l\geq0).
\]
Here the coefficients of $\Delta_G$ are continued holomorphically.
\end{lemma}
\begin{proof}
Use nested coordinate polydiscs about $e$, and translate the chart
by $g$. The coefficients of the operator of order two are bounded on
the larger closed polydisc. Across a loss of radius $t\leq1$, Cauchy's
inequalities therefore bound one application by $Ct^{-2}$, uniformly
in $g$ and $p$. For $l\geq1$ divide the fixed gap in radii into
$l$ equal parts. The resulting bound is $(C'l^2)^l$,
which is at most $(2l)!S^{2l}$ for suitable $S$. The
seminorm version follows by scalarization.
\end{proof}
We next obtain a scalar factorization.
\begin{lemma}\label{lem:fac11-cutoff}
Fix $\beta>b>0$ and a tube $GV$. Suppose that $F\in \cO(GV)$ and, after restriction to a smaller tube if
necessary, satisfies
\[
   \sup_{z\in V}|F(gz)|\le C_F W(g),
   \qquad W(g)=\exp(e^{b r(g)}).
\]
For all sufficiently small $a>0$, choose $0<d<a$ and
$\beta<\lambda<\pi/(2(a+d))$, and let $\kappa_j$ be the group
kernels corresponding to $\phi_{j,a,\lambda}$. Then
\[
 F(e)=\int_G\kappa_1(g)(C_aF)(g)\dd g+
       \int_G\kappa_2(g)F(g)\dd g,\qquad
 C_aF=\sum_{l\ge0}\frac{a^{2l}}{(2l)!}\Delta_G^lF .
\]
The permitted upper bound on $a$ depends on the chart and $\beta$,
not on $C_F$ or on $F$.
\end{lemma}

\begin{proof}
We approximate $F$ by functions to which the scalar $L^2$-identity
applies. The approximation must preserve holomorphy on a common tube. A smooth compactly supported cutoff would not give the
factorial bounds needed for $C_a$. We proceed in two steps.

\emph{1. An analytic replacement for the indicator of a ball.}
Choose once and for all a nonnegative kernel $\eta$ of rate $\beta$
normalized by $\int_G\eta(y^{-1})\dd y=1$. To obtain it, use any
auxiliary scalar pair of rate $\beta$ and transfer it by
Theorem~\ref{thm:group-wave-kernel}. Its two real kernels cannot
both vanish, by \eqref{eq:bezout} on the spectrum of $D$.
Square a nonzero one pointwise and normalize. The integral is finite
since $r(y^{-1})=r(y)$ and Haar volume grows at most exponentially.
This auxiliary choice is independent of the $a$ in the statement.

Smooth the indicator on the closed central ball $B_R$ of radius $R$ by this kernel to obtain
\[
 \chi_R=\mathbf1_{B_R}*\eta,\qquad
 \chi_R(gz)=\int_{B_R} \eta(x^{-1}gz)\dd x .
\]
The second formula continues the first holomorphically to a smaller
tube. The same integral over all of $G$ equals $1$, first on $G$
by left invariance and then on each chart by uniqueness.
With $x=gy$, the integrand is bounded on the smaller chart by
$C\exp(-e^{\beta r(y)})$. Thus $\chi_R$ is uniformly bounded for
all $R,g,z$, and $\chi_R\to1$ for $R\to \infty$ locally uniformly. Indeed, for $g$ in a
compact set the translated balls $g^{-1}B_R$ eventually contain
any fixed ball. On the other hand, for fixed $R$ we have
$r(x^{-1}g)\ge r(g)-R$ in the integral. Hence, for every $N>0$,
\[
 \sup_{z}|\chi_R(gz)|\le C_{R,N}\exp(-N e^{\beta r(g)}).
\]
The constant in this last estimate is not uniform in $R$.

\emph{2. Apply the spectral identity, then remove the approximation.}
Put $F_R=\chi_RF$. On a common chart apply
Lemma~\ref{lem:fac11-cauchy} to this product. With one constant $S$
from the chart it gives the two bounds
\[
 \frac{|\Delta_G^lF_R(g)|}{(2l)!\,S^{2l}}
 \le
 \begin{cases}
   C_{F,R}\exp(-e^{\beta r(g)}) &\text{for fixed }R,\\
   C'_F W(g)                    &\text{uniformly in }R .
 \end{cases}
\]
The first uses the rapid decay of $\chi_R$ and $\beta>b$ and the
second uses only its uniform boundedness. Choose $aS<1$.
The first bound puts all powers in $L^2$ and makes the hyperbolic-cosine
series converge in $L^2$. These powers agree with the operator powers. On the complete manifold $G$ the scalar Laplacian is essentially
self-adjoint on $C_c^\infty(G)$, so its maximal distributional
domain is its operator domain. Iteration gives the claim for every power.
On each bounded spectral interval the series sums to $\cosh(aD)$.
Exhaustion of the spectrum identifies its $L^2$-sum with
$\cosh(aD)F_R$, and the local estimates identify the same sum
pointwise with $C_aF_R$. The spectral identity now gives
\[
 F_R(e)=\int_G\kappa_1(g)(C_aF_R)(g)\dd g+
         \int_G\kappa_2(g)F_R(g)\dd g .
\]
Evaluation at $e$ is legitimate because the kernel rows
$\kappa_j(x^{-1}\,\cdot)$ vary continuously in $L^2$ with $x$,
so each output has a continuous representative.

Local uniform holomorphic convergence gives convergence of every
fixed derivative of $F_R$ to that of $F$. The second bound and
$aS<1$ allow passage through the series and give
$|C_aF_R(g)|+|F_R(g)|\le C''_F W(g)$ independently of $R$.
Since $|\kappa_j|W$ is integrable, dominated convergence proves
the assertion.
\end{proof}

\begin{proof}[Proof of Theorem~\ref{thm:group-factorization}]
Fix $v\in E_n^\omega$ and the requested rate $\alpha>0$.
First choose $\beta>\max(\alpha,b_n,b_{n+1})$.
Note that the orbit map $\gamma_v$ admits a local $E_{n+1}$-valued holomorphic extension to some $U$. We may take $V\Subset U$ relatively compact in its domain and obtain a holomorphic extension of $\gamma_v$ to $GV$ with values in $E_{n+2}$. For each continuous seminorm $p$
on $E_{n+2}$ the step estimate gives
\begin{equation}\label{eq:fac11-orbit-bound}
 \sup_{z\in V} p(\gamma_v(gz))\le C_p w_{n+1}(g)\qquad(g\in G).
\end{equation}
Indeed, the controlling seminorm on $E_{n+1}$ is bounded on
$\gamma_v(\overline V)$.

Now choose $a>0$ small enough for Lemma~\ref{lem:fac11-cutoff}
on this tube with $b=b_{n+1}$, and for $aS<1$ in the local
estimate for $f$. Decrease $a$ if necessary and choose
\begin{equation}\label{eq:group-scalar-parameters}
  0<d<a,\qquad \beta<\lambda<\pi/(2(a+d)).
\end{equation}
The resulting group kernels have rate $\beta$, hence also rate
$\alpha$. By Lemma~\ref{lem:fac11-cauchy} and completeness,
$C_af$ converges holomorphically in $E_{n+1}$ on a smaller chart.
Set $w=(C_af)(e)$. Left invariance of $\Delta_G$ gives
\[
 (C_a\gamma_v)(g)=\pi(g)w .
\]
Indeed each differentiated orbit at $g$ is obtained by applying
the continuous linear map $\pi(g):E_{n+1}\to E_{n+2}$ to the
corresponding derivative at $e$. The same calculation on translated
charts gives the local holomorphic orbit $z\mapsto\pi(g)(C_af)(z)$
of $w$. Thus $w\in E_{n+1}^\omega$.

Finally let $\ell\in E_{n+2}'$. By \eqref{eq:fac11-orbit-bound},
$F=\ell\circ\gamma_v$ satisfies the scalar lemma, and
$(C_aF)(g)=\ell(\pi(g)w)$. Its reproducing identity is exactly
\eqref{eq:group-factorization} tested against $\ell$.
The first vector integral converges in $E_{n+2}$ by the bound
$w_{n+1}$; the second already converges in $E_{n+1}$ by $w_n$.
Since the continuous functionals separate points of $E_{n+2}$,
the vector identity follows.
\end{proof}

\begin{corollary}
For a constant spectrum given by an $F$-representation, the
factorization in Theorem~\ref{thm:group-factorization} takes place
entirely in $E$, with $w\in E^\omega$. For the weighted homogeneous
spaces of the preceding section it applies to every
$v\in E_n(X)^\omega$ with $w\in E_{n+1}(X)^\omega$.
\end{corollary}
\begin{proof}
In the first case exponential orbit growth is bounded by a step
weight as above. In the second use Lemmas~\ref{lemma:step bound}
and~\ref{lemma:step bound 2} and the regularity of $E(X)$.
\end{proof}

The kernels also produce analytic vectors. This gives the inclusion converse
to Theorem~\ref{thm:group-factorization}.

\begin{proposition}\label{prop:Pi-analytic}
Let $u\in E_n$ and $\kappa\in\cA^{\mathrm{dexp}}_{U,\beta}(G)$ with
$\beta>b_n$. Then $\Pi(\kappa)u\in E_{n+1}^\omega$.
\end{proposition}

\begin{proof}
For $s\in U$ put
\[
 F(s)=\int_G\kappa(sg)\,\pi(g)u\dd g .
\]
Let $p\in\cP(E_{n+1})$ and choose $q\in\cP(E_n)$ with
$p(\pi(g)u)\leq w_n(g)q(u)$. For $N>1$ and every compact set $Q\subset U$
containing $e$ we have
\[
 p\bigl(\kappa(sg)\pi(g)u\bigr)
 \leq p_{N,Q}(\kappa)\,C_n\,e^{-(N-1)e^{\beta r(g)}}\,q(u),
 \qquad s\in Q,\ g\in G,
\]
because $b_n<\beta$. The right hand side is integrable over $G$, since $G$ has
at most exponential volume growth. As $E_{n+1}$ is complete and the integrand
is holomorphic in $s$, the integral converges and $F\colon U\to E_{n+1}$ is
holomorphic. For real $s\in U\cap G$ the operator
$\pi(s^{-1})\colon E_{n+1}\to E_{n+2}$ is continuous, and the left invariance
of the Haar measure gives
\[
 \pi(s^{-1})\Pi(\kappa)u=\int_G\kappa(g)\,\pi(s^{-1}g)u\dd g=F(s).
\]
Hence the orbit map of $\Pi(\kappa)u$ is analytic near the identity with
values in $E_{n+1}$. Since $\pi(g_0)\colon E_{n+1}\to E_{n+2}$ is continuous
for every $g_0\in G$, it is analytic on $G$ with values in $E_{n+2}$.
\end{proof}

\begin{corollary}\label{cor:factorization-identity}
For a subspace $F\subseteq E$ let $\Pi(\cA^{\mathrm{dexp}}(G))F$ be the span
of all vectors $\Pi(\kappa)u$ with $u\in F\cap E_n$ and
$\kappa\in\cA^{\mathrm{dexp}}_{U,\beta}(G)$, $\beta>b_n$, for some $n$ and
$U$. Then
\[
 E^\omega=\Pi(\cA^{\mathrm{dexp}}(G))\,E^\omega
        =\Pi(\cA^{\mathrm{dexp}}(G))\,E .
\]
\end{corollary}

\begin{proof}
Let $v\in E^\omega$. By Proposition~\ref{prop:analytic factorization} there is
$n$ with $v\in E_n^\omega$, and Theorem~\ref{thm:group-factorization} with
$\alpha>\max\{b_n,b_{n+1}\}$ shows that
$v\in\Pi(\cA^{\mathrm{dexp}}(G))E^\omega$. The inclusion
$\Pi(\cA^{\mathrm{dexp}}(G))E^\omega\subseteq\Pi(\cA^{\mathrm{dexp}}(G))E$ is
obvious, and $\Pi(\cA^{\mathrm{dexp}}(G))E\subseteq E^\omega$ by
Proposition~\ref{prop:Pi-analytic}.
\end{proof}

\section{Analytic factorization of weakly automorphic forms} \label{sec:automorphic}

We consider now the interesting special case of $X=G/H$ where $H=\Gamma\subseteq G$ is  a lattice in a semisimple Lie group, i.e. a discrete subgroup of cofinite volume. The potential use of the limit $E(X)=\indlim E_n(X)$ in this case is that it can accommodate certain weakly automorphic functions and might suit for a representation theoretic framework for this type of functions. The most prominent example is the modular invariant $j$ on the  upper half-plane, to be discussed in 
detail below.

It became customary in the literature to change from left cosets $g\Gamma \in G/\Gamma$ to right cosets $\Gamma g\in \Gamma\bs G$. The transfer is naturally given by inversion 
$$ G/\Gamma \to \Gamma\bs G , \quad g\Gamma\mapsto (g\Gamma)^{-1}= \Gamma g^{-1}.$$
The genesis of this transfer lies in the fact that Riemannian symmetric spaces $G/K$, for example the upper half-plane $\mathbb H =\SL(2,\R)/\SO(2)$, are  traditionally written as left cosets $gK$. The discrete subgroup $\Gamma$ acts on $G/K$ from the left and therefore in the field of automorphic forms it became custom to work with  $\Gamma\bs G$ instead of $G/\Gamma$.
The adaptation of $w_X$ using left cosets and the left regular representation to right regular is straightforward and we refrain from introducing new notation.

Normalize the invariant measure on $X=\Gamma\bs G$ by $\mu_X(X)=1.$ If $\Gamma$ is cocompact, then $X$ is compact and $w_X$ is bounded.
Consequently, all weighted norms are equivalent to their unweighted
counterparts. In particular,
\[
   E_n(X)=L^p(X)
\]
as topological vector spaces for every $n$, and the inductive system
collapses to the ordinary quasi-regular representation on $L^p(X)$.

If $\Gamma$ is nonuniform, then $X$ is noncompact and $w_X$ is
proper and unbounded. The weighted spaces then allow controlled growth
in the cuspidal directions, and the inductive limit is genuinely larger
than $L^p(X)$.

Because $\mu_X(X)<\infty$, the constant function belongs to every
weighted Banach space:
\[
    \mathbf 1\in E_n(X).
\]
More generally, every function in $L^p(X)$ belongs to every
$E_n(X)$.

\subsection{Siegel sets and Siegel heights} 
We assume now that $G$ is a connected semisimple real algebraic group. 
We fix a maximal compact subgroup $K$ of $G$. For a choice of minimal parabolic $P=MAN$ we obtain a resulting Iwasawa decomposition $G=NAK$.
Write $\Sigma^+ =\Sigma(\af,\nf)\subset \af^*$ for the positive roots and $\Delta \subset \Sigma^+$ for the set of simple roots.
Siegel sets are defined by 
$$\mathfrak S= {\mathfrak S}_{P,t,\omega_N} = \omega_N A_t K$$
where $\omega_N\subset N$ is a compact neighbourhood of $\id\in N$ and for $t\in \R$ one has 
$$A_t=\{ a\in A\mid \alpha(\log a)\geq t, \alpha 
\in \Delta\}.$$ 
Siegel sets have finite volume  \cite[Lemme 12.5]{BorelArithmetic} and for different choices of $P$ they become eventually disjoint for large level $t$, see \cite[Prop. I.9.2]{BorelJi} for the separation of Siegel sets.

If $g=n a k\in\mathfrak S$, a standard reduction-theoretic height has the form
\[
    \operatorname{ht}_{\mathfrak S}(g)
    =
    \max_{\alpha\in\Delta} a^\alpha.
   \]

Notice, after taking logarithms,
\[
    \log\operatorname{ht}_{\mathfrak S}(g)
    \asymp
    1+\|\log a\|.
\]

It is convenient to define $\operatorname{ht}_{\mathfrak S}$ on all of $G$ by setting $\operatorname{ht}_{\mathfrak S}(g)=0$ for $g\not\in \mathfrak S$.

\subsection{Reduction theory}
Let now $G$ be defined over $\mathbb Q$ and let $\Gamma\subseteq G$ be an arithmetic lattice.  We assume for simplicity that $\operatorname{rank}_{\mathbb Q} G = \operatorname{rank}_\R G$ which is satisfied for most classical groups and has the technical advantage that Siegel sets for minimal parabolic subgroups suffice.
We assume that the minimal parabolic $P$ above is defined over $\mathbb Q$. Then reduction theory implies that 
there exist finitely many Siegel sets ${\mathfrak S}_j$, $1\leq j\leq n$, more accurately rational right translates $\mathfrak \Sigma_i =\mathfrak S\gamma_i$ for $\gamma_i \in G_{\mathbb Q}$, such that $F=\cup_{j=1}^n \mathfrak S_j$ is a rough fundamental domain, meaning 
$\Gamma F =G $ and $\{ \gamma\in \Gamma\mid \gamma F \cap F\neq \emptyset\}$ is finite, see \cite[Th. 15.5]{BorelArithmetic}.
  This allows us to define a height on $X$ by 

$$\operatorname{ht}_X(\Gamma g)= \sup_{\substack{\gamma\in \Gamma\\ 1\leq j \leq n}} \operatorname{ht}_{\mathfrak S_j} (\gamma g)$$

On the Siegel fundamental domain $F$, the quotient distance from a fixed compact
subset satisfies a coarse comparison, see \cite[Prop. III.21.16]{BorelJi},
\[
    r_X(\Gamma g)
    \asymp
    1+\|\log a\|,
\]
up to multiplicative and additive constants. Consequently, after
possibly taking positive powers,
\[
    w_X(\Gamma g )
    =
\]
is comparable with the usual reduction-theoretic height:
\[
    C^{-1}\operatorname{ht}_X(\Gamma g)^{\,c}
    \leq 
    w_X(\Gamma g)
    \leq
    C\operatorname{ht}_X(\Gamma g)^{\,C'}
\]
for suitable positive constants $c,C,C'$. The upshot is that for the definition of $E(X)$ we might as well have used $\operatorname{ht}_X$ instead of $w_X$.
\subsection{\texorpdfstring{Weakly automorphic forms contained in 
$E(X)$}{Weakly automorphic forms contained in 
E(X)}}

To describe the forms allowed by these weights, denote by $\mathcal Z(\g)$ the center of $\mathcal U(\g)$. By a {\it weakly automorphic form} we understand a smooth right $K$-finite $\mathcal Z(\g)$-eigenfunction $f$ on $X$. If $f$ in addition is of moderate growth, that is $|f| \leq C  w_X ^N $ for some $C,N>0$, then we call 
$f$ an {\it automorphic form}. 
It is an interesting conjecture of Miatello and Wallach \cite{MW} that every weakly automorphic form is automorphic for irreducible lattices in higher rank. 
In case of $G$ having real rank one, i.e.~$\dim \af=1$, Miatello and Wallach constructed in \cite{MW} families of weakly automorphic forms which are not automorphic. Let us explain 
the most prominent example of the $j$-function on the upper half-plane $\mathbb H=G/K$ for $G=\SL(2,\R)$ and $K=\SO(2)$. 
We first note that any holomorphic function $f$ on $\mathbb H$ is annihilated by the hyperbolic Laplacian and hence has the infinitesimal character of the trivial representation. Hence every $\Gamma$-invariant holomorphic function on $\mathbb H$, viewed as a right $K$-fixed function on $G$ is a weakly automorphic form. We let now $\Gamma=\SL(2,\Z)$ and note that 
$\Gamma$ contains the translation $z\mapsto z+1$.  Now any $1$-periodic holomorphic function on $\mathbb H$ can be naturally viewed as a holomorphic function on the punctured unit disc $D^\times$ with new variable $q:=e^{2\pi i z}$. As such it has a Laurent series $f(q)=\sum_{n\in \Z} a_n q^n$. 
We let $\mathfrak S=\{ z\in \mathbb H\mid |\mathop{\mathrm{Re}}\nolimits z|\leq \frac{1}{2}, \mathop{\mathrm{Im}}\nolimits z\geq \frac{\sqrt{3}}{2}\}$ be the standard Siegel set. 
Since $\frac{1}{|q|}\asymp e^{2\pi \hgt_{\mathfrak S}(z)}$, we see that $f$ is of moderate growth on $\mathfrak S$ if and only if $f(q)$ extends holomorphically 
to $D$.

The modular invariant has expansion $j(z)=q^{-1}+744+O(q)$ at
infinity. For a polynomial $P$, put
$f(\Gamma g)=P(j(g\cdot i))$. We show that $f$ is an analytic vector for right translation.

Indeed, write $g=n_xa_yk$, with $n_xa_y\cdot z=x+yz$.
Choose a relatively compact complex identity neighbourhood $U$ so
small that $ku\cdot i$ ranges in a compact subset of $\mathbb H$ for
$k\in K$ and $u\in\overline U$. This is possible by compactness of
$K$ and $k\cdot i=i$. Thus
\[
      c y\le \mathop{\mathrm{Im}}\nolimits(gu\cdot i)=y\,\mathop{\mathrm{Im}}\nolimits(ku\cdot i)\le C y .
\]
On the standard Siegel set the cusp expansion and periodicity now give
$|P(j(gu\cdot i))|\le C_0\exp(C_P y)$ uniformly in $u$. The bounded part of the set is covered by compactness. Since
$w_X(\Gamma g)\ge c'(1+y)^\delta$ there for some $\delta>0$,
one integer $m$ with $m\delta>1$ absorbs this estimate in the
$F_m(X)$-norm. The formula is independent of the representative of
$\Gamma g$, since $gu\cdot i$ lies in $\mathbb H$.
The scalar Cauchy formula in coordinates on $U$ bounds the Taylor
coefficients in $F_m(X)$ by a common geometric majorant on smaller
polydiscs. Hence $u\mapsto f(\,\cdot\,u)$ is holomorphic there with
values in $F_m(X)$. Translation to any real base point gives an orbit
analytic into $F_{m+1}(X)$. Thus $f\in F_m(X)^\omega$, and
Theorem~\ref{thm:group-factorization} gives its two-term factorization.
Proposition~\ref{prop:p independence} gives the corresponding
analytic-vector assertion in $E(X)$.

\begin{remark} For an arbitrary non-cocompact lattice $\Gamma<\SL(2,\R)$, the compactification of $\Gamma\bs\mathbb H$ is a compact Riemann surface. By Riemann--Roch there exist non-constant meromorphic functions on it with poles only at the cusps. Their lifts are $\Gamma$-invariant holomorphic functions on $\mathbb H$. In each cusp coordinate the finite principal part gives a bound of the form $C\exp(C\,y)$. The preceding argument, applied in the finitely many cusp charts, gives analytic vectors in $E(X)$ and hence two-term factorizations; this applies also to their polynomial combinations.
\end{remark}

\appendix

\section{Topology and algebra structure of \texorpdfstring{$ \cA^{\mathrm{dexp}}(G)$}{A dexp(G)}}
\label{sec:dexp-topological-algebra}
We will endow the algebra  $\cA^{\mathrm{dexp}}(G)$ with a natural topology so that it becomes a Silva space. In particular, it is complete, regular, bornological and reflexive. The algebra operations of multiplication and involutions are shown to be continuous. Finally, we retrieve  $\cA^{\mathrm{dexp}}(G)$  as the analytic vectors for the joint left-right action in the stepwise $G\times G$-module $\cR(G)$ of double-exponentially decaying $L^p$-functions. The factorization Theorem \ref{thm:group-factorization} applies and yields that every $f\in\cA^{\mathrm{dexp}}(G)$ is a sum of two convolutions. In particular, the non-unital algebra $\cA^{\mathrm{dexp}}(G)$ is non-degenerate as a module over itself, i.e. 
$\cA^{\mathrm{dexp}}(G)*\cA^{\mathrm{dexp}}(G)=\cA^{\mathrm{dexp}}(G)$.

\subsection{Topology on \texorpdfstring{$\cA^{\mathrm{dexp}}(G)$}{A\textasciicircum dexp}}
Recall from \eqref{eq:group-Adexp-stage} the constituents $\cA^{\mathrm{dexp}}_{U,\alpha}(G)$ of $\cA^{\mathrm{dexp}}(G)$ 
and note that $\cA^{\mathrm{dexp}}_{U,\alpha}(G)$ becomes a Fr\'{e}chet space when endowed with the family of seminorms

\begin{equation}\notag 
 p_{N,Q}(\kappa)=
 \sup_{g\in G,\ s,t\in Q}e^{N e^{\alpha r(g)}}|\kappa(sgt)|\qquad (Q\Subset U, N>0).
\end{equation}

Take nested symmetric, conjugation-stable coordinate neighbourhoods
\begin{equation}\notag
 \overline{U_{n+1}}\subset U_n,\qquad U_{n+1}^2\subset U_n,\qquad
 U_n\downarrow\{e\},
\end{equation}
forming a neighbourhood basis, and put $\alpha_n=4^{-n}$. Set
\begin{align*}
 \mathcal B_n(G)&=\{\kappa\in\cO(U_n G U_n)\mid \|\kappa\|_n<\infty\},
                 \\
 \|\kappa\|_n&=\sup_{g\in G,\ s,t\in U_n}
                  e^{e^{\alpha_n r(g)}}|\kappa(sgt)|.
                   \end{align*}
The preceding completeness argument
also proves that these single-norm steps are Banach. Since
\begin{equation}\notag
 N e^{\alpha' t}\le e^{\alpha t}+C_{N,\alpha',\alpha}
                   \quad(0<\alpha'<\alpha,\ t\ge0),
\end{equation}
the two step systems include continuously and cofinally into one another
after restriction. Hence the union and its natural topology are
\begin{equation}\label{eq:dexp-Silva-topology}
                 \cA^\de(G)=\indlim_n \mathcal B_n(G).
\end{equation}

\begin{proposition}\label{prop:dexp-compact-links}
The linking maps $\mathcal B_n(G)\to\mathcal B_{n+1}(G)$ are compact.
\end{proposition}
\begin{proof}
For a bounded sequence in $\mathcal B_n(G)$, apply Montel in the two complex parameters
at each of a countable dense set of real centers and take a diagonal
subsequence. Convergence is uniform for $s,t\in\overline{U_{n+1}}$
and $r(g)\le R$ for each fixed $R$. 

On the complementary tail the Cauchy differences in the smaller norm
are bounded by a constant times
$\sup_{v\ge R}\exp(e^{\alpha_{n+1}v}-e^{\alpha_n v})\to0$.
Completeness of the smaller-norm space proves compactness.
\end{proof}
In particular the limit is a Silva space. By Proposition~\ref{prop MV}
it is complete, regular, reflexive and bornological.

\subsection{Convolution and involution}
\begin{proposition}
\label{prop:joint-continuity-convolution}
With the inductive-limit topology of \eqref{eq:dexp-Silva-topology},
multiplication in $\cA^{\mathrm{dexp}}(G)$ is jointly continuous. More precisely,
ordinary convolution defines a continuous bilinear map
\[
 \cA^{\mathrm{dexp}}(G)\times\cA^{\mathrm{dexp}}(G)\longrightarrow\cA^{\mathrm{dexp}}(G),
 \qquad (\kappa,\eta)\longmapsto\kappa*\eta .
\]
\end{proposition}

\begin{proof}
For $\kappa,\eta\in\mathcal B_n(G)$ the convolution formula
\eqref{eq:group-holomorphic-convolution} gives
\begin{equation}\label{eq:convolution-step-estimate}
       \|\kappa*\eta\|_{2n}\le C_n\|\kappa\|_n\|\eta\|_n .
\end{equation}
Indeed, $\max\{r(x),r(x^{-1}g)\}\ge r(g)/2$. Half of the decay
in the integrand therefore gives the factor
$\exp(-\tfrac12 e^{\alpha_n r(g)/2})$, which absorbs the output
weight since $\alpha_{2n}<\alpha_n/2$. The remaining factor is bounded
by $\exp(-\tfrac12 e^{\alpha_n r(x)})$, which is integrable by
exponential volume growth.

To pass to the inductive limit, let $p$ be any continuous seminorm
on $\cA^{\mathrm{dexp}}(G)$ and let $D_i$ be the unit ball of $\mathcal B_i(G)$.
For each $i,j$ we have
\[
    M_{ij}=\sup_{\kappa\in D_i,\ \eta\in D_j}p(\kappa*\eta)<\infty .
\]
Indeed, include both balls in the step indexed by $\max(i,j)$ and
apply \eqref{eq:convolution-step-estimate}. Put
$c_n=\max(\{1\}\cup\{M_{ij}:i,j\le n\})$. Then $M_{ij}\le c_i c_j$.
The absolutely convex hull $V$ of $\bigcup_n c_n^{-1}D_n$ is a
zero-neighbourhood in the locally convex inductive limit, since its
gauge is continuous on every step. Bilinearity now gives
$p(\kappa*\eta)\le1$ for $\kappa,\eta\in V$. This proves continuity
at zero and hence joint continuity.
\end{proof}

Use the modular character $\Delta_{\rm mod}$ in the convention
$$\int f(x^{-1})\dd x=\int f(x)\Delta_{\rm mod}(x^{-1})\dd x.$$
The usual left Haar involution is
\begin{equation}\label{eq:group-involution}
 \kappa^*(g)=\Delta_{\rm mod}(g^{-1})\overline{\kappa(g^{-1})}.
\end{equation}
Its orbit continuation is the product of the continued character
factor and
$\overline{\kappa(\bar t^{-1}g^{-1}\bar s^{-1})}$.
The local character factors are bounded after restriction as 
$\Delta_{\rm mod}(g^{-1})\le Ce^{c r(g)}$ and $r(g^{-1})=r(g)$.
Thus involution is continuous from each step into a later step.

\subsection{The left-right action}
Fix $1<p<\infty$ and let
\[
  \cR_n(G)=L^p\bigl(G,\exp(e^{r(g)/n})\dd g\bigr),
  \qquad
  \cR(G)=\indlim_n\cR_n(G),
\]
where $\dd g$ is left Haar measure. The reflexive Banach steps give
a regular inductive limit by Proposition~\ref{prop MV}. We consider
the left-right action
\[
  L(x,y)f(g)=f(x^{-1}gy).
\]
This action is stepwise of at most double-exponential growth. Indeed,
put $D=r(x)+r(y)$. After the substitution $g=xhy^{-1}$ in the
$p$-th power of the norm, the difference of the weight exponents is
bounded by
\[
  e^{(r(h)+D)/(n+1)}-e^{r(h)/n}
  \le C_n e^D.
\]
This follows by maximizing $e^{D/(n+1)}v^n-v^{n+1}$ for $v\ge0$.
The Haar Jacobian of the right translation by $y^{-1}$ is at most
$e^{c r(y)}$, which is absorbed in the same step bound.
Continuity on each step follows by density of $C_c(G)$ and local
uniformity of the bound.

\begin{proposition}\label{prop:kernel-analytic-vectors}
For the left-right action of $G\times G$ one has
\[
                 \cA^{\mathrm{dexp}}(G)=\cR(G)^\omega,
\]
where an analytic vector is identified with its continuous
representative. Moreover, if $f\in\cR(G)^\omega$, then for all
sufficiently small $a>0$ the vector $C_a^L f$ formed by
\eqref{eq:Ca-vector} for left translation belongs to $\cR(G)^\omega$.
\end{proposition}

\begin{proof}
Let $f\in\cA^{\mathrm{dexp}}_{U,\sigma}(G)$ and choose $m$ with $1/m<\sigma$.
On a smaller parameter neighbourhood the continued translates
$g\mapsto f(x^{-1}gy)$ are bounded by
$C\exp(-e^{\sigma r(g)})$. This majorant belongs to $\cR_m(G)$
by exponential volume growth. Cauchy's formula therefore gives a
holomorphic $\cR_m(G)$-valued extension of the left-right orbit.

Conversely, let $f\in\cR(G)^\omega$. By
Lemma~\ref{lemma:analytic factorization}, its orbit has a
holomorphic extension $F(x,y)$ near $(e,e)$ with values in one
step $\cR_m(G)$. For $X\in\g$, the spatial derivative along
$g\exp(uX)$ is the parameter derivative along $\exp(uX)y$.
This identity holds first for real parameters in the sense of
distributions and then for complex parameters by holomorphic
continuation. Hence on a smaller polydisc Cauchy's estimates bound
in $\cR_m(G)$ all spatial derivatives of $F(x,y)$ up to any fixed
order $k$. Take $k>\dim G/p$. On $B_1(g)$ the weight is at least
$\exp(e^{(r(g)-1)/m})$, so local Sobolev embedding, transported
by left translation, gives
\[
  |F(x,y)(g)|\le C\exp\bigl(-p^{-1}e^{(r(g)-1)/m}\bigr)
\]
uniformly on that polydisc. The same Sobolev embedding gives
continuous representatives depending holomorphically on $(x,y)$
in the local uniform norm. This is the defining kernel estimate
at every rate $\sigma<1/m$, $\sigma>0$.

For the last assertion, shrink the polydisc so that $F(xu,y)$ is
defined for $u$ in a fixed neighbourhood of $e$. By
Lemma~\ref{lem:fac11-cauchy}, for all sufficiently small $a>0$
the series
\[
  \sum_{l\ge0}\frac{a^{2l}}{(2l)!}
     \left.\Delta_{G,u}^{l}F(xu,y)\right|_{u=e}
\]
converges locally uniformly in $\cR_m(G)$ and is holomorphic in
$(x,y)$. For real $x,y$ it equals $L(x,y)C_a^L f$, since
$L(xu,y)=L(x,y)L(u,e)$ and $L(x,y)$ acts continuously from
$\cR_m(G)$ to $\cR_{m+1}(G)$. Thus it extends the joint orbit
of $C_a^L f$.
\end{proof}

\begin{corollary}\label{cor:kernel-self-factorization}
Let \(G\) be a connected real Lie group. For each
\(f\in\cA^\de(G)\) and each prescribed \(\alpha>0\) there are
\(\kappa_1,\kappa_2\in\cA^\de(G)\) of rate at least \(\alpha\)
and \(h\in\cA^\de(G)\) such that
\[
                    f=\kappa_1*h+\kappa_2*f .
\]
In particular, \(\cA^\de(G)\) is the linear span of its convolution
products.
\end{corollary}

\begin{proof}
By Proposition~\ref{prop:kernel-analytic-vectors}, $f$ is a joint
analytic vector in $\cR(G)$. Apply
Theorem~\ref{thm:group-factorization} to the restriction of this
representation to $G\times\{e\}$, with the prescribed rate
$\alpha$ and with $a$ small enough that
$h=C_a^L f\in\cA^{\mathrm{dexp}}(G)$ by the same proposition.
Integrated left translation is ordinary convolution, so the
resulting identity is
\[
                    f=\kappa_1*h+\kappa_2*f .
\]
Both sides are continuous and hence agree everywhere. The span
assertion follows from closure under convolution.
\end{proof}

\end{document}